\documentclass[11pt,letterpaper]{article}
\usepackage[letterpaper,top=1in,bottom=1in,left=1.05in,right=1.05in]{geometry}
\usepackage{lmodern,amsmath,amssymb,amsthm}
\usepackage{tikz,placeins,float}
\usepackage{booktabs,array}
\usetikzlibrary{arrows.meta,decorations.markings}
\usepackage[hidelinks,pdftitle={Nonexistence of critical axisymmetric self-similar Euler profiles}]{hyperref}
\newtheorem{theorem}{Theorem}
\newtheorem{proposition}{Proposition}
\newtheorem{lemma}{Lemma}
\newtheorem{corollary}{Corollary}

\theoremstyle{definition}
\newtheorem{definition}{Definition}
\theoremstyle{remark}
\newtheorem*{remark}{Remark}
\newcommand{\R}{\mathbb R}
\newcommand{\dd}{\mathrm d}
\newcommand{\diver}{\operatorname{div}}
\hypersetup{pdfauthor={Thomas Y. Hou and Changhe Yang},colorlinks=true,linkcolor=blue!55!black,citecolor=blue!55!black,urlcolor=blue!55!black}
\definecolor{fiberteal}{RGB}{0,145,145}

\newif\ifshowrevisions
\showrevisionsfalse
\DeclareRobustCommand{\revision}[1]{\ifshowrevisions{\color{blue}#1}\else#1\fi}

\title{Nonexistence of critical axisymmetric self-similar Euler profiles}
\author{Thomas Y. Hou\thanks{Email: \texttt{hou@cms.caltech.edu}.}
\qquad
Changhe Yang\thanks{Email: \texttt{cyang6@caltech.edu}.}\\[0.5em]
\small Department of Computing and Mathematical Sciences\\
\small California Institute of Technology, Pasadena, CA 91125, USA}
\date{}
\begin{document}
\maketitle
\vspace{-1.5\baselineskip}

\begin{abstract}
We prove that a smooth axis-regular backward self-similar profile of the
three-dimensional axisymmetric Euler equations at the spatial exponent
$\lambda=1/2$ is trivial if its rescaled stream function and first derivatives
vanish at infinity. More generally, sublinear growth of the meridional
velocity leaves only uniform axial flows. Decay of the stream function
and of the rescaled azimuthal vorticity divided by radius also suffices
for triviality. For any spatial exponent, the decay hypotheses of the
main theorem rule out stationary points of the rescaled meridional drift
with nonzero swirl. The proof reduces to an outgoing half-disk. Nonzero swirl
would give a cap away from the axis. We minimize a Lyapunov function
for the drift over the nonisolated stationary points in the closed cap.
Transverse analyticity and elliptic boundary regularity make the minimizing
set a compact one-dimensional manifold with at most one boundary point.
Positive divergence excludes circles, giving a contradiction.
\end{abstract}

\section{Introduction}\label{sec:introduction}

\begingroup
\emergencystretch=2em
Recent work has made substantial progress on finite-time singularity
formation for the three-dimensional incompressible Euler equations
from smooth initial data.
In September 2026, \mbox{OpenAI}~\cite{OpenAIEuler26} presented a proof on $\R^3$
with smooth compactly supported initial velocity, using localized
perturbations on an infinite sequence of separated spatial scales.
\revision{In November 2026, Alp\"oge, Buckmaster, and
Coiculescu~\cite[Theorem~1.1]{ABCEuler26} presented a proof of finite-time
blowup for smooth initial data on $\mathbb{T}^3$ using successive
amplification of localized Craik--Criminale waves at increasingly fine
scales. The velocity remains bounded while the magnitude of the vorticity
at the origin tends to infinity. Both constructions rely on interactions
across multiple scales.}
Whether a singularity can develop from smooth axisymmetric
initial data without a physical boundary, and whether it can be exactly
self-similar, remain questions of interest.\par
\endgroup

For an exact axisymmetric self-similar profile, Constantin, Ignatova,
and Vicol~\cite{CIV} showed that an off-axis stationary point of the
rescaled meridional drift with nonzero swirl forces the spatial exponent
$\lambda=1/2$. At this exponent the rescaled angular momentum is conserved.
We prove that a smooth critical profile is trivial if its stream function
and first derivatives decay at infinity. In fact, sublinear growth of
the meridional velocity forces the profile to be a uniform axial flow.
Combining the nonexistence theorem with the stagnation-point constraint
excludes stationary points with nonzero swirl for any spatial exponent
under the decay hypotheses of the theorem.

\subsection{Self-similar formulation and the critical exponent}
\label{sec:intro-formulation}

We consider the three-dimensional incompressible Euler equations under
axial symmetry. In cylindrical coordinates $(r,z)$ with $r>0$, the radial
and axial velocity components are represented in terms of a stream-function
variable $\phi$ by
\[
 u^r=-r\phi_z,\qquad u^z=2\phi+r\phi_r.
\]
Writing $D_t=\partial_t+u^r\partial_r+u^z\partial_z$ for the material
derivative, the axisymmetric Euler equations take the form
\[
\begin{aligned}
 D_t\left(\frac{u^\theta}{r}\right)
 &=2\phi_z\frac{u^\theta}{r},\\
 D_t\left(\frac{\omega^\theta}{r}\right)
 &=\partial_z\left(\frac{(u^\theta)^2}{r^2}\right),\\
 -\left(\partial_r^2+\frac{3}{r}\partial_r+\partial_z^2\right)\phi
 &=\frac{\omega^\theta}{r}.
\end{aligned}
\]
We seek backward self-similar solutions for $t<0$ with a possible
singularity at $t=0$. Let
\[
 s=-t,\qquad (\xi,\zeta)=\frac{(r,z)}{s^\lambda},
\]
where $\lambda$ is the spatial scaling exponent. The corresponding
self-similar ansatz is
\[
\begin{aligned}
 \frac{u^\theta}{r}(r,z,t)&=s^{-1}U(\xi,\zeta),\\
 \frac{\omega^\theta}{r}(r,z,t)&=s^{-1-\lambda}\Omega(\xi,\zeta),\\
 \phi(r,z,t)&=s^{\lambda-1}\Psi(\xi,\zeta).
\end{aligned}
\]
The angular momentum $ru^\theta$ is conserved along particle trajectories.
Under the self-similar scaling,
\[
 ru^\theta=s^{2\lambda-1}\xi^2U(\xi,\zeta).
\]
Thus, $\lambda=1/2$ is the critical exponent at which the angular momentum
is invariant under the self-similar scaling. Substituting the ansatz into
the axisymmetric Euler equations and henceforth denoting the similarity
coordinates by $(r,z)$, we obtain
\begin{equation}\label{eq:self-similar-lambda}
\begin{aligned}
 V_\lambda\cdot\nabla_{r,z}U+(1-2\Psi_z)U&=0,\\
 V_\lambda\cdot\nabla_{r,z}\Omega+(1+\lambda)\Omega&=\partial_z(U^2),\\
 -\left(\partial_r^2+\frac3r\partial_r+\partial_z^2\right)\Psi&=\Omega,
\end{aligned}
\end{equation}
where the rescaled meridional drift is the sum of the rescaled fluid
velocity and the self-similar dilation:
\begin{equation}\label{eq:drift-lambda}
 V_\lambda=(V_\lambda^r,V_\lambda^z)
 =\bigl(r(\lambda-\Psi_z),\,\lambda z+2\Psi+r\Psi_r\bigr).
\end{equation}
The first equation in~\eqref{eq:self-similar-lambda} and the radial
component of~\eqref{eq:drift-lambda} give the angular momentum identity
\begin{equation}\label{eq:angular-momentum-general-exponent}
 V_\lambda\cdot\nabla_{r,z}(r^2U)=(2\lambda-1)r^2U.
\end{equation}
Suppose that $V_\lambda(p)=0$ at an off-axis point $p$ with $U(p)\ne0$.
Since $r^2U\ne0$ there, we must have $\lambda=1/2$. This is the
stagnation-point constraint of~\cite[Theorem~4.3]{CIV}.

At the critical exponent $\lambda=1/2$, write $V=V_{1/2}$. The system becomes
\begin{equation}\label{eq:original}
\begin{aligned}
 V\cdot\nabla_{r,z} U+(1-2\Psi_z)U&=0,\\
 V\cdot\nabla_{r,z}\Omega+\frac32\Omega&=\partial_z(U^2),\\
 -\left(\partial_r^2+\frac3r\partial_r+\partial_z^2\right)\Psi&=\Omega,
\end{aligned}
\end{equation}
where
\begin{equation}\label{eq:physical-drift}
 V=(V^r,V^z)=\left(r\left(\frac12-\Psi_z\right),
 \frac z2+2\Psi+r\Psi_r\right).
\end{equation}
By an axis-regular scalar profile we mean one that has a smooth even
extension in $r$ across the axis.

\subsection{Main results}
\label{sec:intro-results}

Our main result is the following.
\begin{theorem}[Critical nonexistence]\label{thm:main}
 Let $U,\Omega,\Psi$ be smooth axis-regular real profiles on the closed
 half-plane that solve \eqref{eq:original} for $r>0$. If
 $|\Psi|+|\nabla_{r,z}\Psi|\to0$ as $r^2+z^2\to\infty$, then
 $U=\Omega=\Psi=0$ everywhere.
\end{theorem}

The decay is uniform in all directions, including along the axis.
No decay or boundedness assumption on $U$ or $\Omega$, integrability
assumption, or symmetry in $z$ is imposed. Combining the angular momentum
identity with Theorem~\ref{thm:main} gives the following consequence.

\begin{corollary}[Stationary points with swirl]\label{cor:no-swirl-stagnation}
For any $\lambda\in\R$, let $U,\Omega,\Psi$ be smooth axis-regular real
profiles on the closed half-plane solving
\eqref{eq:self-similar-lambda}--\eqref{eq:drift-lambda} for $r>0$.
If $|\Psi|+|\nabla_{r,z}\Psi|\to0$ as $r^2+z^2\to\infty$, then
$V_\lambda$ has no stationary point at which the swirl $rU$ is nonzero.
\end{corollary}
\begin{proof}
At such a stationary point, $r>0$ and $r^2U\ne0$, so
\eqref{eq:angular-momentum-general-exponent} forces $\lambda=1/2$.
Theorem~\ref{thm:main} then gives $U=\Omega=\Psi=0$, a contradiction.
\end{proof}

The derivative decay assumption can be replaced by decay of $\Omega$.

\begin{corollary}[No derivative decay assumption]\label{cor:decay}
 Theorem~\ref{thm:main} holds also under $\Psi=o(1)$ and $\Omega=o(1)$
 as $R=(r^2+z^2)^{1/2}\to\infty$.
\end{corollary}

In particular, the expected critical decays $\Psi=O(R^{-1})$ and
$\Omega=O(R^{-3})$ suffice without differentiated decay estimates.
The half-disk argument in fact gives a result under a weaker growth
condition on the meridional velocity.

\begin{corollary}[Sublinear meridional velocity]\label{cor:sublinear}
 Let $U,\Omega,\Psi$ satisfy the smoothness, axis-regularity and equation
 hypotheses of Theorem~\ref{thm:main}. If the rescaled meridional fluid
 velocity $v=(-r\Psi_z,2\Psi+r\Psi_r)$ satisfies $|v|=o(R)$ at infinity,
 then $U=\Omega=0$ and $\Psi$ is constant. Thus the remaining velocity
 is a uniform axial flow.
\end{corollary}

\revision{Constantin, Ignatova, and Vicol~\cite[Theorem~4.5]{CIV} proved that
a nontrivial axisymmetric globally self-similar Euler profile satisfying
their hypotheses must have $\lambda\ge 1/2$. For smooth axis-regular
profiles, Corollary~\ref{cor:sublinear} rules out equality. Indeed, their
condition~\cite[(3.5)]{CIV} requires the velocity to grow sublinearly at
infinity and to vanish at the origin. At $\lambda=1/2$ the velocity would
therefore be a uniform axial flow vanishing at the origin, hence identically
zero. Thus every such nontrivial smooth profile satisfies $\lambda>1/2$.}

\revision{The conclusion of Corollary~\ref{cor:no-swirl-stagnation} also
holds if its decay assumption is replaced by $|v|=o(R)$. Indeed, at a
stationary point with nonzero swirl, \eqref{eq:angular-momentum-general-exponent}
forces $\lambda=1/2$. Corollary~\ref{cor:sublinear} then gives $U=0$,
a contradiction.}

The proofs of Corollaries~\ref{cor:decay} and~\ref{cor:sublinear} are given
in Section~\ref{sec:intro-reduction}. These results concern exact
self-similar profiles, not nearly self-similar blowup with a time-dependent
rescaled profile.

\subsection{Relation to numerical critical profiles}
\label{sec:intro-numerical}

The use of physics-informed neural networks (PINNs) to compute self-similar
blowup profiles was pioneered by Wang, Lai, G\'omez-Serrano, and
Buckmaster~\cite{WangLaiGomezBuckmaster23}, who applied this approach to the
Burgers equation, the 2D Boussinesq equations, and the 3D axisymmetric Euler
equations with boundary. Wang et al.~\cite{WangEtAl25} subsequently developed
high-precision PINNs for problems on unbounded domains, improving the accuracy
of the computed Burgers and Boussinesq profiles. In September 2025, Wang et
al.~\cite{WangDeepMind25} further developed this approach to compute families of
unstable self-similar profiles for several fluid models, including the 2D
Boussinesq and incompressible porous media equations. Building on these earlier
works, Ganeshram, Duruisseaux, and Anandkumar~\cite{GDA} computed an approximate
traveling self-similar profile for the axisymmetric Euler equations in the
absence of a physical boundary.

\revision{The final computation in~\cite{GDA} fixes $\lambda=1/2$.
Theorem~\ref{thm:main} applies to any smooth axis-regular exact profile
of the type sought there, provided that $\Psi$ and its first derivatives
vanish uniformly at infinity.}
As noted in~\cite[Section~3.1]{CIV}, the traveling speed $C$ can be
absorbed by $z'=z+C/\lambda$. The exact traveling-wave equations at
$\lambda=1/2$ then reduce to~\eqref{eq:original}. By
Corollary~\ref{cor:decay}, uniform decay of $\Psi$ and $\Omega$ suffices
to exclude a nontrivial smooth exact profile. More generally,
Corollary~\ref{cor:no-swirl-stagnation} excludes a stationary point
with nonzero swirl under its decay hypotheses.

To establish nonlinear stability of an approximate profile, one would need a
sufficiently small residual in the energy norm used in the stability analysis,
which in~\cite{GDA} involves higher-order derivatives. A quantitative bound on
the full residual in this norm is not reported, and the full linear stability
estimate has not yet been established~\cite[supplementary Sections~4.7--4.8, pp.~69--70]{GDA}.

\subsection{Reduction to an outgoing half-disk}
\label{sec:intro-reduction}

We reduce the whole-space problem to an outgoing half-disk. Under the
decay hypothesis of Theorem~\ref{thm:main}, the dilation field dominates
the meridional velocity on sufficiently large half-circles. We need no
sign condition in the interior. For $L>0$, consider the physical half-disk
$\{(r,z):r>0,\ r^2+z^2<L^2\}$.
\begin{proposition}[Half-disk]\label{lem:disk}
 Suppose the profiles are smooth and axis-regular near the closed half-disk
 and solve \eqref{eq:original} on its interior. Assume also that $V$ points
 outward across the open circular boundary, that is,
 \begin{equation}\label{eq:outward-boundary}
  rV^r+zV^z>0\qquad (r>0,\ r^2+z^2=L^2)\,.
 \end{equation}
 Then $U=\Omega=0$ on the half-disk.
\end{proposition}

\begin{proof}[Proof of Theorem~\ref{thm:main} from Proposition~\ref{lem:disk}]
 On the open circular arc, \eqref{eq:physical-drift} gives
 \begin{equation}\label{eq:outward-normal-bound}
 L^{-1}(rV^r+zV^z)=\frac L2+\frac{2z}{L}\Psi
 +\frac r L(z\Psi_r-r\Psi_z)
 \ge\frac L2-2|\Psi|-L|\nabla_{r,z}\Psi|.
 \end{equation}
 By the decay assumption, the right-hand side is positive for sufficiently
 large $L$. Applying Proposition~\ref{lem:disk} on arbitrarily large
 half-disks, we obtain $U=\Omega=0$. The five-dimensional lift
 $(\zeta,z)\mapsto\Psi(|\zeta|,z)$, $\zeta\in\R^4$, is smooth by even axis
 regularity and harmonic by the Poisson equation in \eqref{eq:original}.
 Since it is bounded and tends to zero at infinity, Liouville's theorem
 gives $\Psi=0$.
\end{proof}

\begin{proof}[Proof of Corollary~\ref{cor:decay}]
 Let $\widetilde\Psi(\zeta,z)=\Psi(|\zeta|,z)$ and
 $\widetilde\Omega(\zeta,z)=\Omega(|\zeta|,z)$, $\zeta\in\R^4$.
 By axis regularity and~\eqref{eq:original},
 $-\Delta_{\R^5}\widetilde\Psi=\widetilde\Omega$. The interior Poisson
 gradient estimate \cite[Theorem~3.9]{GT} on the unit ball centered at $x=(\zeta,z)$ gives
 \begin{equation}\label{eq:far-field-gradient}
 |\nabla\widetilde\Psi(x)|\le C\left(
 \sup_{B_1(x)}|\widetilde\Psi|+\sup_{B_1(x)}|\widetilde\Omega|
 \right)=o(1)\qquad (|x|\to\infty).
 \end{equation}
 The last equality follows from uniform decay of both lifted profiles.
 Thus $|\nabla_{r,z}\Psi|=|\nabla\widetilde\Psi|=o(1)$, and
 Theorem~\ref{thm:main} applies.
\end{proof}

\begin{proof}[Proof of Corollary~\ref{cor:sublinear}]
 On $R=L$, the outward normal component of $V=\tfrac12(r,z)+v$ is at
 least $L/2-|v|>0$ for sufficiently large $L$. Proposition~\ref{lem:disk}
 gives $U=\Omega=0$ everywhere. For $r>0$, integrating
 $\partial_r(r^2\Psi)=rv^z$ from the axis yields
 \[
  \Psi(r,z)=\frac1{r^2}\int_0^r\rho v^z(\rho,z)\,\dd\rho,
  \qquad |\Psi(r,z)|\le\tfrac12(C_\varepsilon+\varepsilon R).
 \]
 Here $|v^z(\rho,z)|\le C_\varepsilon+\varepsilon(\rho^2+z^2)^{1/2}\le C_\varepsilon+\varepsilon R$ for $0\le\rho\le r$ and every $\varepsilon>0$,
 and the bound extends to the axis by continuity. The five-dimensional
 harmonic lift of $\Psi$ therefore has sublinear growth. The interior
 gradient estimate on expanding balls shows that it is constant.
 Each $\Psi=C$ with $U=\Omega=0$ gives $v=(0,2C)$.
\end{proof}

\begin{remark}[Nonzero vorticity at linear growth]
The assumption $|v|=o(R)$ in Corollary~\ref{cor:sublinear} cannot be
replaced by $|v|=O(R)$ if we require vanishing vorticity. Set $y=r^2/2$ and $g(y)=3(1-e^{-y})$, and take
\begin{equation*}
 U=0,\qquad \Psi=\frac z2\left(1-\frac{g(y)}{y}\right),\qquad
 \Omega=g''(y)z=-3e^{-y}z\,.
\end{equation*}
The quotient $g(y)/y$ extends smoothly at~$y=0$, so the profiles are axis-regular. Both $g(y)/y$ and $g'(y)$ are bounded for $y\ge0$, giving
\begin{equation*}
 v=\left(\frac r2\left(\frac{g(y)}{y}-1\right),\,(1-g'(y))z\right)=O(R),
 \qquad R=(r^2+z^2)^{1/2}\,.
\end{equation*}
Differentiating $\Psi$ gives $-(\partial_r^2+\frac3r\partial_r+\partial_z^2)\Psi=g''(y)z$. Since $rV^r=g(y)$ and $V^z=(\frac32-g'(y))z$, the vorticity equation in~\eqref{eq:original} follows from
\begin{equation*}
 V\cdot\nabla_{r,z}\Omega+\tfrac32\Omega
 =\bigl(gg'''+(3-g')g''\bigr)z=0\,.
\end{equation*}
The swirl equation holds with $U=0$. This example concerns vorticity;
it does not exhibit a nonzero swirl at linear growth.
\end{remark}

\subsection{Background and related results}
\label{sec:intro-literature}

The Beale--Kato--Majda criterion~\cite{BKM84} implies that a finite-time
blowup at time $T$ from smooth finite-energy Euler data must satisfy
$\int_0^T\|\omega(\cdot,t)\|_{L^\infty}\,\dd t=\infty$. In the whole space,
Elgindi~\cite{Elgindi21} constructed self-similar
blowup for axisymmetric Euler without swirl with $C^{1,\alpha}$ velocity for
small $\alpha>0$. Elgindi, Ghoul, and Masmoudi~\cite{EGM21} established stability
and obtained finite-energy solutions. C\'ordoba, Mart\'inez-Zoroa, and
Zheng~\cite{CMZZ25} constructed finite-energy blowup solutions with
$C^{1,\alpha}$ velocity smooth away from the origin by a multiscale method,
while Elgindi and Pasqualotto~\cite{EP23} used the Taylor--Couette instability.
More recently, Shkoller~\cite{Shkoller26}, Chen~\cite{ChenSharpI,ChenSharpII},
and Shao, Wei, Zhang, and Zhang~\cite{SWZZ26} established blowup throughout
the range $0<\alpha<1/3$ for axisymmetric Euler without swirl. Shkoller used a
Lagrangian approach, Chen proved asymptotically self-similar blowup from
finite-energy data, and Shao et al.\ constructed self-similar solutions in
$d\geq3$ dimensions for $0<\alpha<1-2/d$. Bang and Cheskidov~\cite{BangCheskidov26} obtained
blowup from a single initial vorticity in every $C^\alpha$, $0<\alpha<1/3$.
This range is sharp in view of global regularity for finite-energy no-swirl
flows with compactly supported vorticity at $\alpha>1/3$~\cite{Danchin07}
and $\alpha=1/3$~\cite{SWZ26}. These results concern data of finite regularity,
rather than smooth data.

For axisymmetric Euler with swirl, Luo and Hou~\cite{LuoHouPNAS14,LuoHouMMS14}
found numerical evidence of a singularity at the boundary of an axially
periodic cylinder. Chen and Hou~\cite{ChenHou21}, inspired by
Elgindi~\cite{Elgindi21}, proved blowup at a boundary for $C^{1,\alpha}$
velocity with small $\alpha>0$. Their later work established nearly self-similar
blowup at a boundary from smooth finite-energy initial data by proving
nonlinear stability of an approximate profile~\cite{ChenHouPNAS25,ChenHouAnalysis,ChenHouNumerics25}.
The problem considered here concerns exact self-similarity in the absence of
a physical boundary.

Several numerical studies have investigated singularity formation in the
interior. Hou, Jin, and Liu~\cite{HouJinLiu18} observed a traveling self-similar
singularity along the axis in modified axisymmetric models with relatively weak
convection. Hou and Huang~\cite{HouHuang22} studied a two-scale traveling-wave
scenario using vanishing numerical viscosity. Hou~\cite{HouInterior23} observed
nearly self-similar growth with a spatial scaling exponent close to $1/2$ and
possible logarithmic corrections. In addition to the stagnation-point constraint
at $\lambda=1/2$, Constantin, Ignatova, and Vicol~\cite[Theorems~4.3 and~4.5]{CIV}
obtained $\lambda\geq1/2$ for nontrivial axisymmetric self-similar profiles under
their regularity and far-field assumptions (their exponent $\gamma$ is our
$\lambda$).

Earlier nonexistence results for exact or asymptotically self-similar Euler
singularities include those of Chae~\cite{Chae07Exact,Chae07Asymptotic}, Chae
and Shvydkoy~\cite{ChaeShvydkoy13}, and Bronzi and Shvydkoy~\cite{BronziShvydkoy15}.
Chae and Tsai~\cite{ChaeTsai15} also studied self-similar ansatzes motivated by
the Luo--Hou computations. A difficulty in applying earlier integrability
criteria to the critical case is the relatively slow far-field decay. For
example, the vorticity criterion in~\cite{ChaeShvydkoy13} requires $L^p$
integrability of the full vorticity profile for some $p<3\lambda$, in addition
to decay of the strain. At $\lambda=1/2$, the expected vorticity decay
$O(R^{-2})$ need not give $L^p$ integrability for $p<3/2$, and the expected
velocity decay $O(R^{-1})$ need not give finite energy. Chae~\cite[Section~2]{Chae07Exact}
used conservation of angular momentum under additional integrability conditions.
Our result does not require integrability of the velocity, vorticity, or
angular momentum, nor decay of the angular momentum at infinity.

\subsection{Main ideas of the proof}
\label{sec:intro-geometry}

\paragraph{Geometric structure from conservation and positive divergence.}
At the critical exponent $\lambda=1/2$, the squared angular
momentum $\Theta$ is conserved by the meridional drift.
In area coordinates, the drift $G$ satisfies
\[
 G\cdot\nabla\Theta=0,
 \qquad
 \diver G=\frac32.
\]
These two identities, together with the outward boundary
condition on the half-disk, impose a strong geometric
constraint on the level curves of $\Theta$.
Every positive regular level curve contains a unique
stationary point, through which a smooth stationary arc
passes transversely.
The backward trajectories along the level curve converge
to this stationary point.

If the swirl is nonzero, we can choose a positive regular
level curve $\Gamma$ that, together with a portion of the
outer boundary, encloses a cap $A$ away from the axis.
The cap is backward invariant, and its boundary contains
exactly one stationary point.

\paragraph{Lyapunov function and backward speed control.}
Using the positive divergence of $G$, we construct a
Lyapunov function $H$ satisfying
\[
 G\cdot\nabla H=|G|^2,
 \qquad
 \nabla H=0\quad\text{on }\{G=0\}.
\]
These identities give two useful properties.
First, $H$ is constant along every stationary arc.
Second, the variation of $H$ along a trajectory controls
the integral of its squared speed.

Let $K$ denote the set of nonisolated stationary points.
We minimize $H$ over $K$ in the closed cap and define
\[
 m=\min_{K\cap\overline A}H,
 \qquad
 M=\{x\in K\cap\overline A:H(x)=m\}.
\]

For any point $x\in A$ on a positive regular level,
its backward trajectory converges to a stationary
point $p_x\in K\cap\overline A$.
The Lyapunov identity gives
\[
 \begin{aligned}
 \int_{-\infty}^0|G(\Phi_t^G(x))|^2\,\dd t
 &=H(x)-H(p_x)\\
 &\le H(x)-m.
 \end{aligned}
\]
Using the boundedness of $DG$, we further obtain
\[
 \sup_{t\le0}|G(\Phi_t^G(x))|^2
 \le C(H(x)-m).
\]

Near an interior minimizer $e\in M\cap A$, this uniform speed
bound keeps backward trajectories on positive regular levels
arbitrarily slow, enabling the local confinement argument below.

\paragraph{Local confinement and vacuum regions.}
Near a nonisolated stationary point, the linearization
of $G$ has eigenvalues $0$ and $3/2$.
We construct a smooth coordinate chart $X(b,s)$ such
that all nearby stationary points lie on $b=0$, and
each transverse fiber through a nonisolated stationary
point is invariant under the flow.

Near an interior minimizer $e\in M\cap A$, the backward speed
bound allows us to confine backward trajectories on positive
regular levels to a local coordinate neighborhood.
The confinement, together with the invariance of the
transverse fibers, implies that every such trajectory
lies on an invariant fiber.
Consequently,
\[
 \Theta(X(b,s))=F(s).
\]

Moreover, by the density of positive regular values,
$F$ must be constant on any parameter interval containing
no nonisolated stationary points.
The vorticity transport equation then implies that
$\Omega=0$ throughout the corresponding strip.

In this way, a gap in the set of nonisolated stationary
points gives rise to a vacuum region bounded locally
by an invariant transverse fiber.

We establish the real analyticity of the transverse
fibers by exploiting backward transverse contraction
and elliptic estimates.
Invariance of the analytic fiber bounding a vacuum
region provides analytic boundary data for the stream
function.
Elliptic boundary regularity, together with the
accumulation of stationary points at the crossing,
then forces a stationary half-arc to extend into the
vacuum region, yielding a contradiction.

\paragraph{Global contradiction.}
By ruling out vacuum strips, we show that the stationary
set is locally a smooth curve near every point of $M\cap A$.
Since $H$ is constant along stationary arcs, the
minimizing set $M$ is itself a nonempty compact
one-dimensional manifold.
Its only possible boundary point is the unique
stationary point on $\Gamma$.

However, each connected component of a compact
one-dimensional manifold with boundary is either a
closed interval or a circle.
A closed interval has two boundary points, while
a circle of stationary points contradicts the positive
divergence of $G$ by the divergence theorem.
This contradiction rules out nonzero swirl.

\begin{figure}[!htbp]
\centering
\begin{tikzpicture}[>=Stealth,font=\small,
  frame/.style={draw=black!40,rounded corners=2pt,minimum width=4.85cm,minimum height=3.12cm},
  cell/.style={align=center,inner sep=0pt,text width=4.65cm},
  link/.style={->,thick,draw=black!70}]
 \node[frame,fill=teal!5] (a) at (0,0) {};
 \node[frame,fill=blue!5] (b) at (5.38,0) {};
 \node[frame,fill=red!4] (c) at (10.76,0) {};
\node[cell] at (0,1.28) {\textbf{Global estimate}};
 \node[cell] at (5.38,1.28) {\textbf{Local structure}};
 \node[cell] at (10.76,1.28) {\textbf{Contradiction}};
 \node[cell] at (0,.62) {Minimize $H$ on nonisolated\\stationary points in a cap};
 \node[cell] at (5.38,.62) {Confinement near\\an interior minimizer};
 \node[cell] at (10.76,.62) {Compact minimizing set\\with at most one endpoint};
 \node[cell] at (0,-.16) {$G\cdot\nabla H=|G|^2$\\on backward orbits};
 \node[cell] at (5.38,-.16) {Analytic fibers and\\continuation into vacuum};
 \node[cell] at (10.76,-.16) {Positive divergence\\excludes circles};
 \node[cell] at (0,-1.00) {\textbf{Backward speed bound}};
 \node[cell] at (5.38,-1.00) {\textbf{Smooth stationary arcs}};
 \node[cell] at (10.76,-1.00) {\textbf{No nonzero swirl}};
 \foreach \x in {0,5.38,10.76}{
   \draw[black!25,line width=.35pt] (\x-2.1,-.59)--(\x+2.1,-.59);
 }
 \draw[link] (a)--(b); \draw[link] (b)--(c);
 \node[font=\footnotesize] at (0,-1.84) {Lemma~\ref{lem:speed}};
 \node[font=\footnotesize] at (5.38,-1.84) {Proposition~\ref{prop:local-min}};
 \node[font=\footnotesize] at (10.76,-1.84) {Proposition~\ref{lem:disk}};
\end{tikzpicture}
\caption{Logical order of the proof.}
\label{fig:overview-order}
\end{figure}
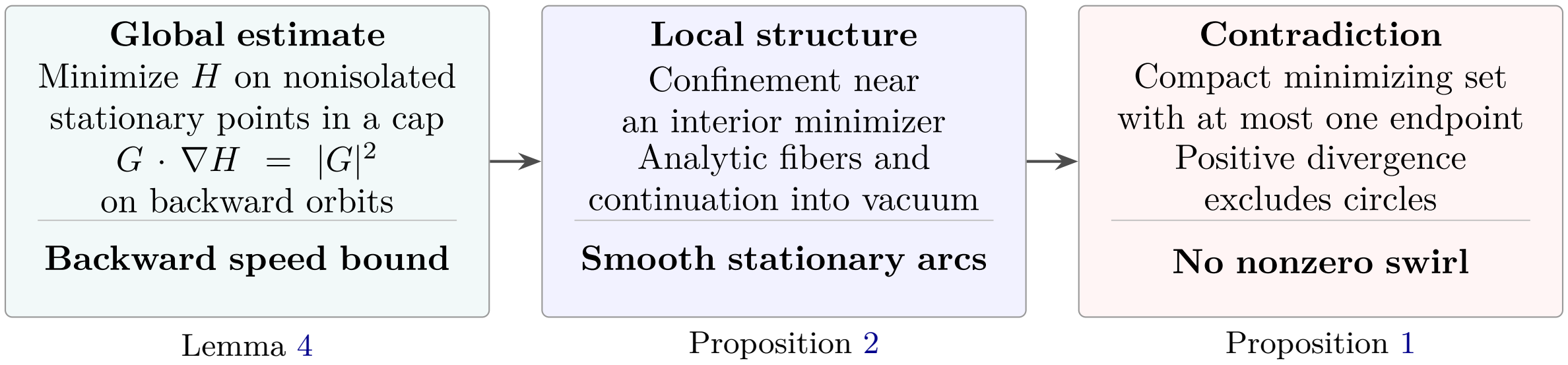

\paragraph{Organization of the proof.}
Figure~\ref{fig:overview-order} summarizes the logical
structure of the proof.
Section~\ref{sec:bounded-domain} establishes the geometric
structure, constructs the Lyapunov function, and derives
the backward speed bound.
Section~\ref{sec:local-min} establishes the local manifold
structure near the minimizing set.
Appendices~\ref{app:dilation} and
\ref{app:transverse-analyticity} provide the dilation
construction and transverse analyticity estimates,
respectively.

\section{Proof of the half-disk result}\label{sec:bounded-domain}
We work under the hypotheses of Proposition~\ref{lem:disk}. A regular level of the squared angular momentum will give us a region away from the axis. There we use a Lyapunov function to reduce the proof to a local statement at certain stationary points.

\subsection{Area coordinates}
The change $y=r^2/2$ sends the cylindrical area element $r\,\dd r\,\dd z$ to Lebesgue area. In $(y,z)$, denote the squared angular momentum by $\Theta$, the Stokes stream function by $\psi$, and the transported vector field by $G$.
\begin{equation}\label{eq:def}
\begin{gathered}
 y=\frac{r^2}{2},\qquad \Theta=r^4U^2=4y^2U^2,\qquad \psi=r^2\Psi=2y\Psi,\\
 G=(rV^r,V^z)=\left(y-\psi_z,\frac z2+\psi_y\right).
\end{gathered}
\end{equation}
The physical profiles on the right of~\eqref{eq:def} are evaluated at $r=\sqrt{2y}$. In particular, $\partial_r=r\partial_y$ and $V\cdot\nabla_{r,z}=G\cdot\nabla$, where $\nabla$ and $\diver$ without subscripts act in $(y,z)$. The same notation is used for $\Omega$ in both coordinate systems.

In these variables, \eqref{eq:original} gives the system
\begin{equation}\label{eq:area}
\begin{gathered}
 G=\left(y-\psi_z,\frac z2+\psi_y\right),\\
 G\cdot\nabla \Theta=0,\qquad \diver G=\tfrac32,\qquad
 \partial_z G_1-2y\partial_y G_2=2y\Omega,\\
 G\cdot\nabla\Omega+\tfrac32\Omega=\frac{\Theta_z}{4y^2},\qquad
 2y\psi_{yy}+\psi_{zz}=-2y\Omega.
\end{gathered}
\end{equation}

By~\eqref{eq:def} and~\eqref{eq:physical-drift}, the chain rule~$\partial_r=r\partial_y$ gives
\begin{equation*}
 \psi_y=2\Psi+r\Psi_r,\qquad \psi_z=2y\Psi_z,\qquad G=(rV^r,V^z)=\left(y-\psi_z,\tfrac z2+\psi_y\right)\,.
\end{equation*}

The transport of $y$ cancels the swirl coefficient in \eqref{eq:original}. Indeed, $G\cdot\nabla y=y(1-2\Psi_z)$ by \eqref{eq:def} and \eqref{eq:physical-drift}, so
\[
 \begin{aligned}
  G\cdot\nabla(4y^2U^2)
   &=8yU^2(G\cdot\nabla y)+8y^2U(G\cdot\nabla U)\\
   &=8y^2U\bigl[V\cdot\nabla_{r,z}U+(1-2\Psi_z)U\bigr]=0.
 \end{aligned}
\]
The vorticity source becomes $\partial_z(U^2)=\Theta_z/(4y^2)$. For the stream-function equation in~\eqref{eq:original}, $\partial_r=r\partial_y$ and $\psi=2y\Psi$ give
\[
 \begin{aligned}
  2y\psi_{yy}+\psi_{zz}
   &=2y\bigl(2y\Psi_{yy}+4\Psi_y+\Psi_{zz}\bigr)\\
   &=2y\left(\partial_r^2+\tfrac3r\partial_r+\partial_z^2\right)\Psi
    =-2y\Omega.
 \end{aligned}
\]
The mixed derivatives in $\diver G$ cancel by~\eqref{eq:area}. Its weighted curl follows from the stream-function equation in~\eqref{eq:area}. Thus
\[
 \begin{aligned}
  \diver G&=1+\tfrac12=\tfrac32,\\
  \partial_z G_1-2y\partial_y G_2&=-\psi_{zz}-2y\psi_{yy}=2y\Omega.
 \end{aligned}
\]

In area coordinates the half-disk is $D=\{(y,z):y>0,\ 2y+z^2<L^2\}$. Since $G\cdot\nabla(2y+z^2)=2(rV^r+zV^z)$, hypothesis~\eqref{eq:outward-boundary} becomes
\begin{equation}\label{eq:area-boundary-drift}
 G\cdot\nabla(2y+z^2)>0 \qquad (y>0,\ 2y+z^2=L^2)\,.
\end{equation}

\noindent
Write $\Phi_\tau^G$ for the flow of~$G$, defined by
\begin{equation*}
 \partial_\tau\Phi_\tau^G(x)=G\bigl(\Phi_\tau^G(x)\bigr)\,,\qquad \Phi_0^G(x)=x\,,
\end{equation*}
which is smooth up to~$y=0$ since even axis regularity makes~$\Psi(\sqrt{2y},z)$ smooth there.

Transport keeps the vorticity source zero along trajectories through critical points of~$\Theta$. This turns local constancy of~$\Theta$ into vacuum.

\begin{lemma}[Vorticity on the critical set]\label{lem:vac}
Under the hypotheses of Proposition~\ref{lem:disk}, if $x\in D$ and $\nabla\Theta(x)=0$, then $\Omega(x)=0$.
\end{lemma}

\begin{proof}
Since $G_1=0$ on $y=0$, uniqueness prevents trajectories starting in $D$ from reaching the axis in finite time. By~\eqref{eq:area-boundary-drift}, backward trajectories cannot exit through the curved boundary either. Thus
\[
\Phi_{-T}^G(x)\in D,\qquad T\geq 0.
\]
The conservation law in~\eqref{eq:area} gives $\Theta(\Phi_\tau^G(x))=\Theta(x)$. Differentiating in $x$ gives
\begin{equation}\label{eq:transported-gradient}
 \nabla\Theta(\Phi_\tau^G(x))
 =\bigl(\nabla_{y,z}\Phi_\tau^G(x)\bigr)^{-\mathsf T}\nabla\Theta(x)\,.
\end{equation}
By~\eqref{eq:transported-gradient}, $\Theta_z$ vanishes along the backward orbit of a critical point. The vorticity equation in~\eqref{eq:area} is homogeneous there and gives
\begin{equation*}
 \Omega(x)=e^{-3T/2}\Omega(\Phi_{-T}^G(x))\longrightarrow0
\end{equation*}
as $T\to\infty$, since $\Omega$ is bounded on $\overline D$.
\end{proof}

\begin{definition}[Vacuum region]\label{def:vacuum}
An open set is a \emph{vacuum region} if~$\Theta$ is constant and~$\Omega=0$ throughout it.
\end{definition}

\subsection{Level curves and stationary arcs}\label{sec:regular-levels}

Because~$G$ preserves~$\Theta$ and exits across the curved boundary, boundary-to-boundary arcs of constant~$\Theta$ tangent to~$G$ trap backward orbits in~$D$. Below we define these \emph{level curves}, \emph{regular} levels, and \emph{stationary arcs} of~$G$.

\begin{definition}[Level curve]
A \emph{level curve} is a $C^2$ embedded arc in~$\{\Theta=c\}$ ($c\ge0$) tangent to~$G$, with interior in~$D$ and endpoints on the open curved boundary.
\end{definition}

\begin{definition}[Regular level curve and value]\label{def:regular}
A level curve $\Gamma$ is \emph{regular} if $\nabla\Theta\ne0$ throughout~$\Gamma$.
A value $c>0$ is a \emph{positive regular value} of~$\Theta$ if each connected component of $\{\Theta=c\}\cap\overline D$ is a regular level curve.
\end{definition}

\begin{definition}[Stationary arc]
A \emph{stationary arc} is a compact smooth embedded interval on which~$G$ vanishes.
\end{definition}

The next lemma establishes abundant positive regular values and links level curves with stationary arcs through transverse crossings.

\begin{lemma}[Level curves and stationary arcs]\label{lem:cap}
Under the hypotheses of Proposition~\ref{lem:disk}, the following hold.
\begin{enumerate}
 \item[(i)] Almost every $c>0$ is a positive regular value of~$\Theta$. In particular, positive regular values are dense in~$(0,\infty)$.
 \item[(ii)] Each regular level curve has a unique stationary point, where a stationary arc crosses it transversely.
\end{enumerate}
In~(ii), the forward flow points away from the stationary point on both branches, so backward orbits on them converge to it.
\end{lemma}

\begin{proof}
For~(i), by the smoothness assumption in Proposition~\ref{lem:disk}, $\Theta$ is smooth on~$W\cap\{y>0\}$ for an open neighborhood~$W$ of~$\overline D$ (including the curved boundary). Since~$\Theta=0$ on~$y=0$, Sard's theorem on~$W\cap\{y>0\}$ gives $\nabla\Theta\ne0$ on~$\{\Theta=c\}\cap\overline D$ for almost every~$c>0$. At such~$c$, $G$ is tangent to~$\{\Theta=c\}$ by~\eqref{eq:area} and transverse to the curved boundary by~\eqref{eq:area-boundary-drift}, so $\{\Theta=c\}\cap\overline D$ is a compact smooth $1$-manifold with boundary. A circle component would bound a region~$B\subset D$ by convexity, contradicting
\begin{equation}\label{eq:closed-invariant-flux}
 0<\tfrac32|B|=\int_{\partial B}(G_1\,\dd z-G_2\,\dd y)=0\,,
\end{equation}
so every component is a regular level curve and~$c$ is a positive regular value.\par

For~(ii), let~$\Gamma$ be a regular level curve. The conservation law in~\eqref{eq:area} gives, on~$\overline D$ near~$\Gamma$ and its endpoints,
\begin{equation}\label{eq:level-tangent}
 G=a\nabla^\perp\Theta,\qquad
 \nabla^\perp\Theta=(-\Theta_z,\Theta_y),\qquad
 a=\frac{G\cdot\nabla^\perp\Theta}{|\nabla\Theta|^2}\,.
\end{equation}
Taking the divergence of~\eqref{eq:level-tangent} and using $\diver\nabla^\perp\Theta=0$ and the divergence identity in~\eqref{eq:area}, we obtain
\begin{equation}\label{eq:regular}
 \nabla^\perp\Theta\cdot\nabla a=\tfrac32,\qquad G\cdot\nabla a=\tfrac32a\,.
\end{equation}
Orient~$\Gamma$ by~$\nabla^\perp\Theta$ and label its endpoints~$q_-,q_+$ in that order. By~\eqref{eq:level-tangent} and~\eqref{eq:area-boundary-drift}, at both endpoints we have
\begin{equation*}
 a\nabla^\perp\Theta\cdot\nabla(2y+z^2)=G\cdot\nabla(2y+z^2)>0\,.
\end{equation*}
Thus~$\Gamma$ meets the boundary transversely, pointing into~$D$ at~$q_-$ and out at~$q_+$. Together with the arclength derivative from~\eqref{eq:regular}, this gives
\begin{equation}\label{eq:regular-level-signs}
 a(q_-)<0<a(q_+),\qquad \frac{\dd a}{\dd\ell}
 =\frac{3}{2|\nabla\Theta|}>0\,.
\end{equation}
By~\eqref{eq:regular-level-signs}, $a$ has a unique zero~$p$ in the interior of~$\Gamma$. By~\eqref{eq:level-tangent}, $p$ is stationary and the signs of~$a$ give forward flow away from~$p$ on both branches.

Since $\nabla\Theta\ne0$ near~$\Gamma$, we have $\{G=0\}=\{a=0\}$ locally by~\eqref{eq:level-tangent}. At~$p$, $\dd a/\dd\ell\ne0$, so the implicit function theorem gives a smooth stationary arc crossing~$\Gamma$ transversely at~$p$. Backward orbits stay on the compact branches and converge monotonically to~$p$, the only zero of~$a$.
\end{proof}

\subsection{A Lyapunov function for the drift}\label{sec:lyapunov}

We want to control a whole backward trajectory by the value of a function at its starting point. The one-form~$\omega=G_1\,\dd y+G_2\,\dd z$ takes the value~$|G|^2$ on~$G$. We may subtract a multiple of the flux form~$\beta=G_1\,\dd z-G_2\,\dd y$ without changing this value, since~$\beta(G)=0$. We choose the multiplier to make the resulting form exact. The positive divergence~$\kappa:=3/2$ makes the required correction bounded.

\begin{lemma}[Lyapunov function]\label{lem:lyapunov}
There exists~$H\in C^1(D)$ such that
\begin{equation}\label{eq:lyapunov}
 G\cdot\nabla H=|G|^2\quad\text{in }D\,,
 \qquad \nabla H=0\quad\text{on }\{G=0\}\cap D\,.
\end{equation}
\end{lemma}

\begin{proof}
Write~$c=\partial_yG_2-\partial_zG_1$. Since backward trajectories stay in~$D$ and~$c$ is bounded, the smooth functions
\begin{equation*}
 h_T(x)=\int_0^T e^{-\kappa t}c(\Phi_{-t}^G(x))\,\dd t
\end{equation*}
converge uniformly to a continuous function~$h$. Using~$\Phi_{-t}^G(\Phi_s^G(x))=\Phi_{s-t}^G(x)$ and substituting~$u=t-s$, we obtain
\begin{equation*}
\begin{aligned}
 \bigl((G\cdot\nabla+\kappa)h_T\bigr)(x)
 &=\left.\frac{\dd}{\dd s}\right|_{s=0}\Bigl(e^{\kappa s}h_T\bigl(\Phi_s^G(x)\bigr)\Bigr)
 =\left.\frac{\dd}{\dd s}\right|_{s=0}\int_{-s}^{T-s}e^{-\kappa u}c\bigl(\Phi_{-u}^G(x)\bigr)\,\dd u\\
 &=c(x)-e^{-\kappa T}c\bigl(\Phi_{-T}^G(x)\bigr)\,.
\end{aligned}
\end{equation*}
Since~$\omega-h_T\beta=(G_1+h_TG_2)\,\dd y+(G_2-h_TG_1)\,\dd z$ and~$\diver G=\kappa$, it follows that
\begin{equation*}
\begin{aligned}
 \dd(\omega-h_T\beta)
 &=\bigl(\partial_y(G_2-h_TG_1)-\partial_z(G_1+h_TG_2)\bigr)\,\dd y\wedge\dd z\\
 &=\bigl(c-\diver(h_TG)\bigr)\,\dd y\wedge\dd z
 =\bigl(c-(G\cdot\nabla+\kappa)h_T\bigr)\,\dd y\wedge\dd z\\
 &=e^{-\kappa T}(c\circ\Phi_{-T}^G)\,\dd y\wedge\dd z\,.
\end{aligned}
\end{equation*}
For any closed triangle~$\triangle\subset D$, Stokes' theorem gives
\begin{equation*}
 \left|\oint_{\partial\triangle}(\omega-h_T\beta)\right|
 =\left|\iint_{\triangle}e^{-\kappa T}(c\circ\Phi_{-T}^G)\,\dd y\,\dd z\right|
 \le e^{-\kappa T}\|c\|_{L^\infty(D)}|\triangle|\longrightarrow0
\end{equation*}
as~$T\to\infty$. By uniform convergence of~$h_T$, $\oint_{\partial\triangle}(\omega-h\beta)=0$ for every triangle in~$D$. Write~$f=(f_1,f_2):=(G_1+hG_2,\,G_2-hG_1)$, so that~$\omega-h\beta=f_1\,\dd y+f_2\,\dd z$ is continuous on~$D$. Since~$D$ is convex, fix~$x_0\in D$ and define~$H(x)=\int_{[x_0,x]}(f_1\,\dd y+f_2\,\dd z)$ along straight segments. For~$e_1=(1,0)$ and small~$\varepsilon\ne0$, the zero integral around the triangle with vertices~$x_0,x,x+\varepsilon e_1$ gives
\begin{equation*}
 \frac{H(x+\varepsilon e_1)-H(x)}{\varepsilon}
 =\frac{1}{\varepsilon}\int_0^\varepsilon f_1(x+se_1)\,\dd s
 \longrightarrow f_1(x)
 \qquad(\varepsilon\to0)
\end{equation*}
by continuity of~$f_1$, and similarly~$\partial_zH=f_2$ along~$e_2=(0,1)$. Since~$f_1,f_2$ are continuous, $H\in C^1(D)$ with
\begin{equation*}
 \nabla H=(G_1+hG_2,\,G_2-hG_1)\,.
\end{equation*}
Hence~$G\cdot\nabla H=G_1(G_1+hG_2)+G_2(G_2-hG_1)=|G|^2$ in~$D$. Because~$h$ is continuous on~$D$, $G=0$ immediately implies~$\nabla H=0$, proving~\eqref{eq:lyapunov}.
\end{proof}

\subsection{Minimizing over stationary points in a cap}\label{sec:min-cap}

\begin{figure}[!htbp]
 \centering
 \begin{tikzpicture}[
   font=\small, line cap=round, line join=round,
   boundary/.style={draw=black!64,line width=.7pt},
   level/.style={draw=blue!75!black,line width=.9pt},
   stationary/.style={draw=black,line width=1.2pt},
   arrow/.style={-{Stealth[length=2mm,width=1.4mm]}}
 ]
  \node[font=\small\bfseries] at (2.55,2.74) {Off-axis cap};
  \coordinate (levelEndUpper) at ({2.39+.60760*1.3^2},1.3);
  \coordinate (levelEndLower) at ({2.39+.60760*1.3^2},-1.3);
  \tikzset{test label/.style={inner sep=1.5pt,font=\small}}
  \fill[blue!8]
    plot[domain=-1.3:1.3,samples=35,variable=\h] ({5.25-1.08471*\h*\h},\h)
    -- plot[domain=1.3:-1.3,samples=35,variable=\h] ({2.39+.60760*\h*\h},\h)
    -- cycle;
  \draw[boundary]
    plot[domain=-2.2:2.2,samples=55,variable=\h] ({5.25-1.08471*\h*\h},\h)
    -- cycle;
  \draw[level]
    plot[domain=-1.3:1.3,samples=35,variable=\h] ({2.39+.60760*\h*\h},\h);
  \draw[level,arrow]
    plot[domain=.50:1.13,samples=16,variable=\h] ({2.39+.60760*\h*\h},\h);
  \draw[level,arrow]
    plot[domain=-.50:-1.13,samples=16,variable=\h] ({2.39+.60760*\h*\h},\h);
  \draw[level,arrow] (4.40,.74)--(5.02,1.16);
  \draw[level,arrow] (4.40,-.74)--(5.02,-1.16);
  \draw[stationary] (1.76,-.17) .. controls (2.04,-.10) and (2.21,-.02) .. (2.39,0)
    .. controls (2.68,.03) and (3.05,.17) .. (3.43,.13);
  \fill (2.39,0) circle[radius=1.5pt] node[below right] {$p$};
  \fill[blue!75!black] (levelEndUpper) circle[radius=1.5pt] node[test label,above right] {$q_+$};
  \fill[blue!75!black] (levelEndLower) circle[radius=1.5pt] node[test label,below right] {$q_-$};
  \node[anchor=south west,inner sep=1pt] at (0,2.22) {$y=0$};
  \node at (1.48,.95) {$D$};
  \node at (3.70,-.58) {$A$};
  \node[left,text=blue!75!black] at (2.59,.70) {$\Gamma$};
  \node at (3.83,2.03) {$2y+z^2=L^2$};
  \draw[black!62,arrow] (-.95,-2.53)--(-.29,-2.53) node[right,inner sep=1pt] {$y$};
  \draw[black!62,arrow] (-.95,-2.53)--(-.95,-1.87) node[above,inner sep=1pt] {$z$};

 \end{tikzpicture}
 \caption{Schematic of an off-axis cap~$A$, with a stationary crossing at~$p$ and blue arrows marking forward drift.}\label{fig:cap}
\end{figure}
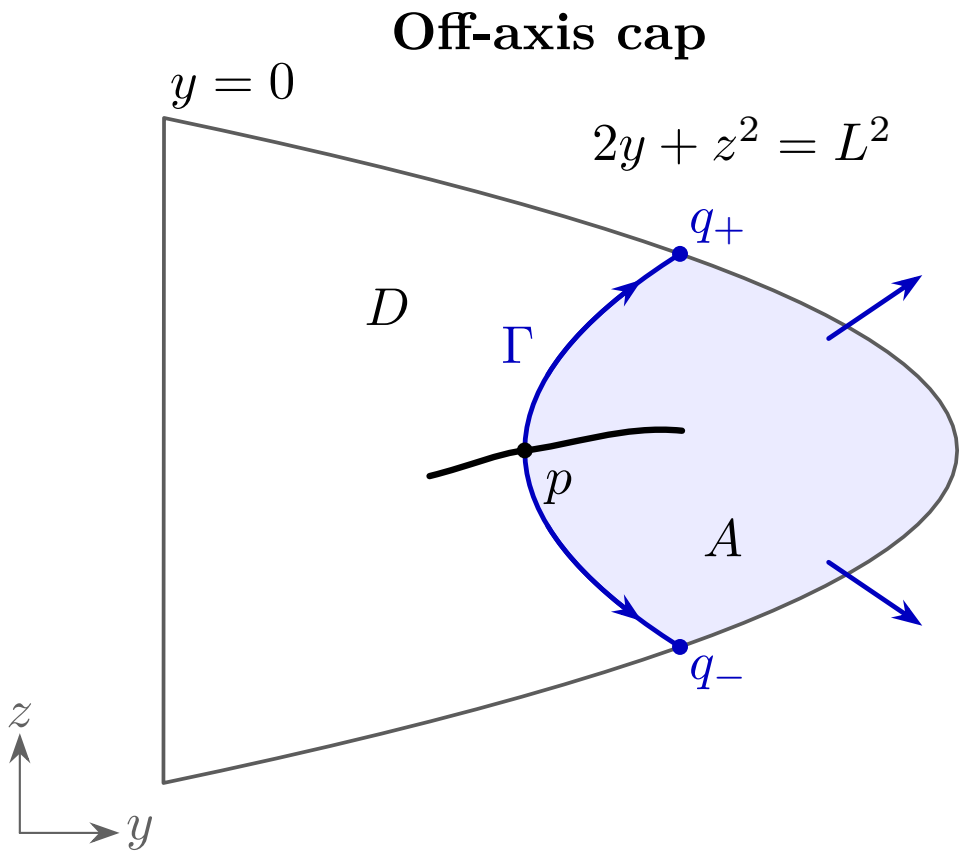

Suppose~$U\not\equiv0$ in~$D$. Since~$\Theta$ vanishes on the axis and is positive somewhere, Lemma~\ref{lem:cap}(i) gives a positive regular value attained in~$D$. Choose any component~$\Gamma$ of this level. Let~$A$ be the open \emph{cap} bounded by~$\Gamma$ and the arc of the curved boundary joining its endpoints, as in Figure~\ref{fig:cap}. The minimum of~$y$ on~$\overline A$ is attained on~$\partial A$, so~$\overline A$ stays away from the axis. The cap is backward invariant by~\eqref{eq:area-boundary-drift} and uniqueness along~$\Gamma$.

Let~$K$ be the set of nonisolated stationary points in~$D$. This set is relatively closed in~$D$, and~$K\cap\overline A$ is compact in~$D$ since~$G$ has no zeros on the curved boundary. By Lemma~\ref{lem:cap}(ii), a stationary arc crosses~$\Gamma$ transversely at its unique stationary point~$p$. Hence~$K\cap\partial A=\{p\}$. Define
\begin{equation}\label{eq:cap-min-set}
 m=\min_{K\cap\overline A}H\,,\qquad
 M=\{x\in K\cap\overline A:H(x)=m\}\,.
\end{equation}
The minimizing set~$M$ is nonempty and compact.

\begin{lemma}[Backward speed bound]\label{lem:speed}
Let~$L_G=\sup_D\|DG\|$. If~$x\in A$ and~$\Theta(x)$ is a positive regular value, then
\begin{equation}\label{eq:backward-speed}
 \sup_{t\le0}|G(\Phi_t^G(x))|^2\le 2L_G\bigl(H(x)-m\bigr)\,.
\end{equation}
\end{lemma}

\begin{proof}
Set~$x(t)=\Phi_t^G(x)$ for~$t\le0$, so that~$x'(t)=G(x(t))$. Since~$\Theta(x)$ is a positive regular value, Lemma~\ref{lem:cap}(ii) implies that~$x(t)$ converges as~$t\to-\infty$ to a stationary point~$p_x$ lying on a stationary arc; in particular, $p_x\in K$. Because~$x\in A$ and~$A$ is backward invariant, $x(t)\in A$ for all~$t\le0$, so~$p_x\in K\cap\overline A\subset D$ and~$H(p_x)\ge m$ by~\eqref{eq:cap-min-set}.

By~\eqref{eq:lyapunov}, $\frac{\dd}{\dd t}H(x(t))=G(x(t))\cdot\nabla H(x(t))=|G(x(t))|^2$. Integrating over~$[-T,0]$ and letting~$T\to\infty$ using continuity of~$H$ at~$p_x$ gives
\begin{equation*}
 \int_{-\infty}^0 |G(x(t))|^2\,\dd t
 =\lim_{T\to\infty}\bigl(H(x)-H(x(-T))\bigr)
 =H(x)-H(p_x)\le H(x)-m\,.
\end{equation*}
Moreover, differentiating~$|G(x(t))|^2$ along the orbit gives
\begin{equation*}
 \left|\frac{\dd}{\dd t}|G(x(t))|^2\right|
 =\bigl|2G(x(t))\cdot DG(x(t))G(x(t))\bigr|
 \le 2L_G|G(x(t))|^2\,.
\end{equation*}
For any~$t\le0$ and~$T>-t$, integrating from~$-T$ to~$t$ yields
\begin{equation*}
 |G(x(t))|^2-|G(x(-T))|^2
 =\int_{-T}^t\frac{\dd}{\dd s}|G(x(s))|^2\,\dd s
 \le 2L_G\int_{-T}^t|G(x(s))|^2\,\dd s\,.
\end{equation*}
Letting~$T\to\infty$ and using~$G(x(-T))\to G(p_x)=0$, we obtain
\begin{equation*}
 |G(x(t))|^2\le 2L_G\int_{-\infty}^0|G(x(s))|^2\,\dd s\le 2L_G\bigl(H(x)-m\bigr)\,.
\end{equation*}
Taking the supremum over~$t\le0$ yields~\eqref{eq:backward-speed}.
\end{proof}

The bound tends to zero as~$x$ approaches any point of~$M\cap A$ through positive regular levels. In Section~\ref{sec:local-min} we use this to keep such trajectories in a local chart and prove the following result.

\begin{proposition}[Stationary arcs at a minimum]\label{prop:local-min}
For every~$e\in M\cap A$ there is a neighborhood~$W\subset A$ of~$e$ in which~$\{G=0\}\cap W$ is a smooth embedded open interval.
\end{proposition}

\begin{proof}[Proof of Proposition~\ref{lem:disk} assuming Proposition~\ref{prop:local-min}]
\textbf{Step 1. Constancy along stationary arcs.} For any smooth stationary arc~$\sigma$ in~$D$, Lemma~\ref{lem:lyapunov} gives~$\nabla H=0$ on~$\sigma$, so
\begin{equation*}
 \frac{\dd}{\dd s}H(\sigma(s))=\nabla H(\sigma(s))\cdot\sigma'(s)=0\,.
\end{equation*}
Thus~$H$ is constant along every stationary arc.

\textbf{Step 2. Manifold structure of~$M$.} For~$e\in M\cap A$, Proposition~\ref{prop:local-min} gives a neighborhood~$W\subset A$ in which~$I:=\{G=0\}\cap W$ is a smooth open interval. Every point of~$I$ is nonisolated and satisfies~$H\equiv H(e)=m$, so
\begin{equation*}
 I\subset M\cap W\subset\{G=0\}\cap W=I
 \quad\Longrightarrow\quad
 M\cap W=I\,.
\end{equation*}
Thus~$M\cap A$ is a smooth one-dimensional manifold without boundary.

Since~$K\cap\partial A=\{p\}$, we have~$M\setminus A\subset\{p\}$. If~$p\in M$, Lemma~\ref{lem:cap}(ii) and~\eqref{eq:level-tangent} show that near~$p$, $\{G=0\}$ is a single stationary arc crossing~$\Gamma$ transversely; its half in~$\overline A$ satisfies~$H\equiv m$ and gives the local neighborhood of~$p$ in~$M$. Hence~$M$ is a nonempty compact smooth one-dimensional manifold with boundary~$\partial M\subset\{p\}$.

\textbf{Step 3. Contradiction.} Each connected component of~$M$ is diffeomorphic to either a closed interval or a circle. A closed interval has two boundary points, which is impossible since~$|\partial M|\le1$, whereas a circle of stationary points contradicts~\eqref{eq:closed-invariant-flux}. Hence~$U\equiv0$ in~$D$. By~\eqref{eq:def} and Lemma~\ref{lem:vac}, $\Omega\equiv0$ in~$D$, and continuity gives the conclusion on~$\overline D$.
\end{proof}

\section{Stationary arcs at a minimum}\label{sec:local-min}

Fix~$e\in M\cap A$. To prove Proposition~\ref{prop:local-min}, we first place all nearby stationary points on a smooth curve~$q(s)$ with a local moving basis~$(v(s),q'(s))$ aligned with the eigenbasis of~$DG$ on~$S$ (Section~\ref{sec:dilation-geom}), and extend it via a dilation equation to a chart~$X(b,s)$ of transverse \emph{fibers} invariant on~$S$ (Section~\ref{sec:dilation}). The backward speed bound~\eqref{eq:backward-speed} then forces~$\Theta$ to depend only on~$s$, turning open parameter intervals outside~$S$ into vacuum strips (Section~\ref{sec:confinement}). Finally, fiber analyticity and elliptic boundary regularity continue a stationary half-arc into any such strip, forcing every parameter near~$0$ into~$S$ (Section~\ref{sec:continuation}).

\subsection{Geometry near a nonisolated stationary point}\label{sec:dilation-geom}

Let~$e\in M\cap A$. At any nonisolated stationary point~$q$, the inverse function theorem implies that~$DG(q)$ is singular. Together with the constant divergence condition~\eqref{eq:area}, this gives
\begin{equation}\label{eq:stationary-linearization}
 \det DG(q)=0\,,\qquad
 \operatorname{tr}DG(q)=\kappa\,,\qquad
 \operatorname{spec}DG(q)=\{0,\kappa\}\,,
\end{equation}
where~$\kappa=3/2$.

Since~$DG(e)$ has rank one, we may choose a component~$G_j$ with~$\nabla G_j(e)\ne0$. By the implicit function theorem, the local zero set of~$G_j$ is a smooth embedded curve~$q(s)$, parametrized by~$s\in I_0$, where~$I_0$ is an open interval containing~$0$ and~$q(0)=e$.

Every nearby stationary point lies on this curve, although the curve itself need not consist entirely of stationary points. Define
\begin{equation*}
 S=\{s\in I_0:q(s)\in K\}\,,
\end{equation*}
where~$K$ is the set of nonisolated stationary points. For~$s\in S$, the accumulation of stationary points along~$q$ implies
\begin{equation*}
 DG(q(s))q'(s)=0\,.
\end{equation*}
Thus~$q'(s)$ spans the zero eigenspace of~$DG(q(s))$.

We next choose a smooth transverse direction~$v(s)$ along~$q(s)$, which agrees with the~$\kappa$-eigendirection whenever~$s\in S$. Choose a constant vector~$w_0$ such that~$DG(e)w_0\ne0$, and set
\begin{equation*}
 v(s)=\frac{DG(q(s))w_0}{\det\bigl(DG(q(s))w_0,q'(s)\bigr)}\,.
\end{equation*}
At~$s=0$, the numerator belongs to the~$\kappa$-eigenspace of~$DG(e)$, while~$q'(0)$ spans its kernel. Hence the denominator is nonzero at~$s=0$ and remains nonzero after shrinking~$I_0$ (with~$S=\{s\in I_0:q(s)\in K\}$).

By construction,
\begin{equation}\label{eq:det-norm}
 \det\bigl(v(s),q'(s)\bigr)=1\qquad(s\in I_0)\,.
\end{equation}
Moreover, for~$s\in S$, the range of~$DG(q(s))$ is precisely its~$\kappa$-eigenspace, so
\begin{equation}\label{eq:kappa-eigen}
 DG(q(s))v(s)=\kappa v(s)\qquad(s\in S)\,.
\end{equation}
We will use~$q(s)$ and~$v(s)$ as the initial position and initial tangent vector of the transverse fiber to be constructed below. The determinant normalization~\eqref{eq:det-norm} ensures that the Jacobian determinant of the resulting chart equals one along~$b=0$.

\subsection{Construction of the transverse chart}\label{sec:dilation}

Having constructed the curve~$q(s)$ and the transverse direction~$v(s)$, we now construct a smooth coordinate chart with two essential properties: a dilation structure needed for transverse analyticity and invariance of the fibers through nonisolated stationary points needed for confinement.

\begin{lemma}[Transverse fibers]\label{lem:fibers}
There exists a smooth coordinate chart~$X(b,s)$ on a rectangle~$(-b_*,b_*)\times I_*$ about~$(0,0)$, with~$I_*\subset I_0$, satisfying
\begin{equation}\label{eq:Y-initial}
 X(0,s)=q(s)\,,\qquad X_b(0,s)=v(s)\,,
\end{equation}
and
\begin{equation}\label{eq:J-initial}
 J:=\det DX>0\,,\qquad J(0,s)=1\,.
\end{equation}
Writing~$P=G\circ X$, we have the following properties:
\begin{enumerate}
 \item[(i)] For every~$n\ge2$,
 \begin{equation}\label{eq:diff-dilation}
  \kappa(b\partial_b+n)\partial_b^nX=\partial_b^nP\,.
 \end{equation}
 \item[(ii)] For every~$s\in S\cap I_*$,
 \begin{equation}\label{eq:stationary-fiber}
  G\bigl(X(b,s)\bigr)=\kappa bX_b(b,s)\,.
 \end{equation}
\end{enumerate}
\end{lemma}

We first establish a general solvability result for the dilation equation and then use it to construct the desired chart.

\subsubsection{A general dilation lemma}\label{sec:dilation-general}

To construct transverse fibers with prescribed initial positions and tangent vectors, we first consider the dilation equation
\begin{equation*}
 \kappa tW'(t)=G\bigl(W(t)\bigr)\,,\qquad W(0)=a\,,\quad W'(0)=u\,.
\end{equation*}
However, evaluating the equation and its first derivative at~$t=0$ gives the compatibility conditions
\begin{equation*}
 G(a)=0\,,\qquad DG(a)u=\kappa u\,.
\end{equation*}
These conditions hold for~$a=q(s)$ and~$u=v(s)$ when~$s\in S$, but need not hold for general initial data.

To construct a smooth family of curves for all nearby initial data, we therefore consider the modified equation
\begin{equation}\label{eq:modified-dilation}
 \kappa tW'(t)=G\bigl(W(t)\bigr)-G(a)+t\bigl(\kappa u-DG(a)u\bigr)\,.
\end{equation}
The correction ensures compatibility with the prescribed initial data and vanishes whenever the original compatibility conditions hold. Moreover, since the correction is affine in~$t$, it disappears after two or more differentiations. This preserves the dilation structure needed for the transverse analyticity estimates.

\begin{lemma}[Local solvability of the dilation equation]\label{lem:dilation-general}
Let~$G$ be a smooth vector field near~$e\in\R^2$, with~$G(e)=0$ and
\begin{equation*}
 \operatorname{spec}DG(e)=\{0,\kappa\}\,,\qquad \kappa>0\,.
\end{equation*}
For~$(a,u)$ sufficiently close to~$(e,0)$, the modified dilation equation~\eqref{eq:modified-dilation} admits a solution of the form
\begin{equation}\label{eq:dilation-decomp}
 W_{a,u}(t)=a+tu+w_{a,u}(t)\,,\qquad t\in[-1,1]\,,
\end{equation}
where
\begin{equation}\label{eq:remainder-init}
 w_{a,u}(0)=w_{a,u}'(0)=0\,.
\end{equation}
The remainder~$w_{a,u}$ is unique among sufficiently small~$C^2$ remainders and depends smoothly on~$(a,u)$ as a~$C^2$-valued map. Furthermore, it satisfies the dilation symmetry
\begin{equation}\label{eq:dilation-symmetry}
 w_{a,\lambda u}(t)=w_{a,u}(\lambda t)\,,\qquad |\lambda|\le1\,.
\end{equation}
\end{lemma}

\begin{proof}
See Appendix~\ref{app:dilation}.
\end{proof}

The dilation symmetry~\eqref{eq:dilation-symmetry} ensures that rescaling the initial tangent vector corresponds to re\-pa\-ram\-e\-triz\-ing the same curve. We use this property below to construct a smooth transverse chart.

\subsubsection{Proof of the transverse fibers lemma}\label{sec:dilation-proof}

\begin{proof}[Proof of Lemma~\ref{lem:fibers}]
Applying Lemma~\ref{lem:dilation-general} with~$a=q(s)$ and the sufficiently small initial tangent vector~$u=bv(s)$, we define
\begin{equation*}
 X(b,s):=W_{q(s),bv(s)}(1)\,.
\end{equation*}
The smooth dependence of~$w_{a,u}$ on~$(a,u)$ ensures that~$X$ is smooth in both variables. By~\eqref{eq:dilation-decomp} and~\eqref{eq:dilation-symmetry},
\begin{equation}\label{eq:Y-W-transfer}
 X(tb,s)=W_{q(s),bv(s)}(t)\,,\qquad |t|\le1\,.
\end{equation}

Evaluating~\eqref{eq:Y-W-transfer} and its first~$t$-derivative at~$t=0$ using~\eqref{eq:remainder-init}, taking~$b\ne0$ for the derivative identity, gives~\eqref{eq:Y-initial}. Together with~\eqref{eq:det-norm}, this yields
\begin{equation*}
 J(0,s)=\det\bigl(v(s),q'(s)\bigr)=1\,.
\end{equation*}
Hence, by the inverse function theorem, $X$ is a smooth coordinate chart with~$J>0$ after restricting to a sufficiently small rectangle~$(-b_*,b_*)\times I_*$ around~$(0,0)$, establishing~\eqref{eq:J-initial}.

Substituting~\eqref{eq:Y-W-transfer} into~\eqref{eq:modified-dilation} and evaluating at~$t=1$, we obtain
\begin{equation*}
\begin{aligned}
 \kappa bX_b(b,s)
 ={}&G\bigl(X(b,s)\bigr)-G(q(s))\\
 &+b\bigl(\kappa v(s)-DG(q(s))v(s)\bigr)\,.
\end{aligned}
\end{equation*}
Using~\eqref{eq:Y-initial} and~$P=G\circ X$, we obtain
\begin{equation}\label{eq:prepared-transport}
 \kappa bX_b(b,s)=P(b,s)-P(0,s)+b\bigl(\kappa v(s)-P_b(0,s)\bigr)\,.
\end{equation}
Differentiating~\eqref{eq:prepared-transport} $n\ge2$~times with respect to~$b$ eliminates the affine correction and gives~\eqref{eq:diff-dilation}.

For~$s\in S\cap I_*$, the definition of~$S$ and~\eqref{eq:kappa-eigen} give
\begin{equation*}
 P(0,s)=0\,,\qquad P_b(0,s)=DG(q(s))v(s)=\kappa v(s)\,.
\end{equation*}
Thus~\eqref{eq:prepared-transport} reduces to~\eqref{eq:stationary-fiber}, completing the proof.
\end{proof}

By~\eqref{eq:stationary-fiber}, for each fixed~$s\in S\cap I_*$, the corresponding fiber is locally invariant under the flow of~$G$, and the dynamics along it are given by
\begin{equation*}
 \dot b=\kappa b\,,\qquad \dot s=0\,.
\end{equation*}
Since the~$b$-interval is symmetric about zero, integration gives
\begin{equation}\label{eq:backward-fiber-flow}
 \Phi_t^G\bigl(X(b,s)\bigr)=X(be^{\kappa t},s)\,,\qquad t\le0\,.
\end{equation}
In particular, using~\eqref{eq:Y-initial},
\begin{equation}\label{eq:backward-fiber-limit}
 \lim_{t\to-\infty}\Phi_t^G\bigl(X(b,s)\bigr)=q(s)\,.
\end{equation}
These properties will be used in the confinement argument below.

\subsection{Confinement near a minimum}\label{sec:confinement}

The construction in Section~\ref{sec:dilation} ensures that~$\Theta$ is constant along the invariant fibers with~$s\in S$. We now use the backward speed estimate~\eqref{eq:backward-speed} to extend this property to the entire coordinate chart near~$e$.

Shrink the chart~$(-b_*,b_*)\times I_*$ from Lemma~\ref{lem:fibers} so that its image lies in~$A$ and the zero set of~$G_j$ in the chart is exactly~$b=0$. Recall that~$S\cap I_*$ is relatively closed in the parameter interval~$I_*$ of the chart.

\begin{lemma}[Confinement near a minimum]\label{lem:confinement}
There exists an open rectangle
\begin{equation*}
 Q_1=(-b_1,b_1)\times I\,,\qquad 0\in I\subset I_*\,,
\end{equation*}
about~$(0,0)$ inside the chart such that, for every~$(b,s)\in Q_1$,
\begin{equation}\label{eq:confinement-implication}
 \Theta\bigl(X(b,s)\bigr)\text{ is a positive regular value}
 \quad\Longrightarrow\quad s\in S\,.
\end{equation}
Consequently, on~$Q_1$,
\begin{equation}\label{eq:fiber-source}
\begin{aligned}
 \Theta\bigl(X(b,s)\bigr)&=F(s):=\Theta\bigl(q(s)\bigr)\,,\\
 F'(s)&=0\,,\qquad s\in I\setminus S\,.
\end{aligned}
\end{equation}
\end{lemma}

\begin{proof}
We first prove~\eqref{eq:confinement-implication} by constructing two rectangles about~$(0,0)$,
\begin{equation*}
 Q_1=(-b_1,b_1)\times I\,,\qquad Q_2=[-b_2,b_2]\times[s_-,s_+]\,,
\end{equation*}
with~$\overline{Q_1}\subset\operatorname{int}Q_2$ and~$Q_2\subset(-b_*,b_*)\times I_*$, such that every point~$(b,s)\in Q_1$ on a positive regular level of~$\Theta$ stays in~$X(Q_2)$ backward in time:
\begin{equation}\label{eq:confinement-trap}
 \Theta\bigl(X(b,s)\bigr)\text{ is a positive regular value}
 \quad\Longrightarrow\quad
 \Phi_t^G\bigl(X(b,s)\bigr)\in X(Q_2)
 \quad\text{for all }t\le0\,.
\end{equation}

\textbf{Step 1. Choice of~$Q_2$ and~$Q_1$.} Choose~$Q_2\subset(-b_*,b_*)\times I_*$ so that neither~$q(s_-)$ nor~$q(s_+)$ is an isolated stationary point (possible since isolated stationary points are countable). Because all stationary points in the chart lie on~$b=0$, we have~$G\circ X\ne0$ on~$b=\pm b_2$; each vertical edge~$s=s_\pm$ is either locally invariant by~\eqref{eq:stationary-fiber} ($s_\pm\in S$) or satisfies~$G\circ X\ne0$ throughout ($s_\pm\notin S$). By continuity and compactness, there exists~$\delta>0$ such that
\begin{equation*}
 |G\circ X|\ge\delta
\end{equation*}
on every edge of~$\partial Q_2$ other than the invariant vertical edges~$s=s_\pm\in S$.

Next choose~$Q_1$ with~$\overline{Q_1}\subset\operatorname{int}Q_2$. Since~$H(X(0,0))=H(e)=m$ by~\eqref{eq:Y-initial} and~\eqref{eq:cap-min-set}, shrinking~$Q_1$ ensures
\begin{equation*}
 2L_G|H\circ X-m|<\delta^2\qquad\text{on }Q_1\,.
\end{equation*}

\textbf{Step 2. Proof of~\eqref{eq:confinement-trap} and~\eqref{eq:confinement-implication}.} Let~$x=X(b,s)$ with~$(b,s)\in Q_1$, and assume~$\Theta(x)$ is a positive regular value. By~\eqref{eq:backward-speed},
\begin{equation*}
 \bigl|G(\Phi_t^G(x))\bigr|^2\le 2L_G\bigl(H(x)-m\bigr)<\delta^2\,,\qquad t\le0\,.
\end{equation*}
Suppose the backward trajectory~$\Phi_t^G(x)$ ($t\le0$) leaves~$X(Q_2)$. Because~$|G(\Phi_t^G(x))|<\delta$, its exit point on~$X(\partial Q_2)$ must lie on an invariant vertical edge~$s=s_\pm\in S$. By~\eqref{eq:backward-fiber-flow}, however, any orbit meeting that edge remains on it inside~$X(Q_2)$ for all backward time, a contradiction. Hence~\eqref{eq:confinement-trap} holds (Figure~\ref{fig:confinement}).

\begin{figure}[!htbp]
 \centering
 \begin{tikzpicture}[font=\small,line cap=round,
   edge/.style={draw=black!75,line width=1pt},
   fiber/.style={draw=fiberteal,line width=1.15pt},
   arrow/.style={-{Stealth[length=2.1mm,width=1.5mm]}}]
  \fill[blue!8] (-2.25,-.89) rectangle (2.25,.89);
  \draw[blue!75!black,dashed] (-2.25,-.89) rectangle (2.25,.89);
  \draw[black!35] (-4.1,0)--(4.1,0);
  \draw[edge] (-4.1,1.58)--(4.1,1.58)--(4.1,-1.58)--(-4.1,-1.58);
  \draw[fiber] (-4.1,-1.58)--(-4.1,1.58);
  \draw[fiber,arrow] (-4.1,.38)--(-4.1,1.12);
  \draw[fiber,arrow] (-4.1,-.38)--(-4.1,-1.12);
  \fill (-4.1,0) circle (1.45pt);
  \fill (0,0) circle (1.45pt) node[below=2pt] {$X^{-1}(e)$};
  \node at (0,.51) {$Q_1$};
  \node at (3.17,1.03) {$Q_2$};
  \node[above] at (0,1.58) {$b=b_2$};
  \node[below] at (0,-1.58) {$b=-b_2$};
  \node[left,text=fiberteal,align=center] at (-4.18,0) {$s=s_-$\\invariant\\fiber};
  \node[right,align=center] at (4.18,0) {$s=s_+$\\$|G\circ X|\ge\delta$};
 \end{tikzpicture}
 \caption{Confinement in chart coordinates: backward orbits from~$Q_1$ on a positive regular level stay in~$Q_2$.}
 \label{fig:confinement}
\end{figure}
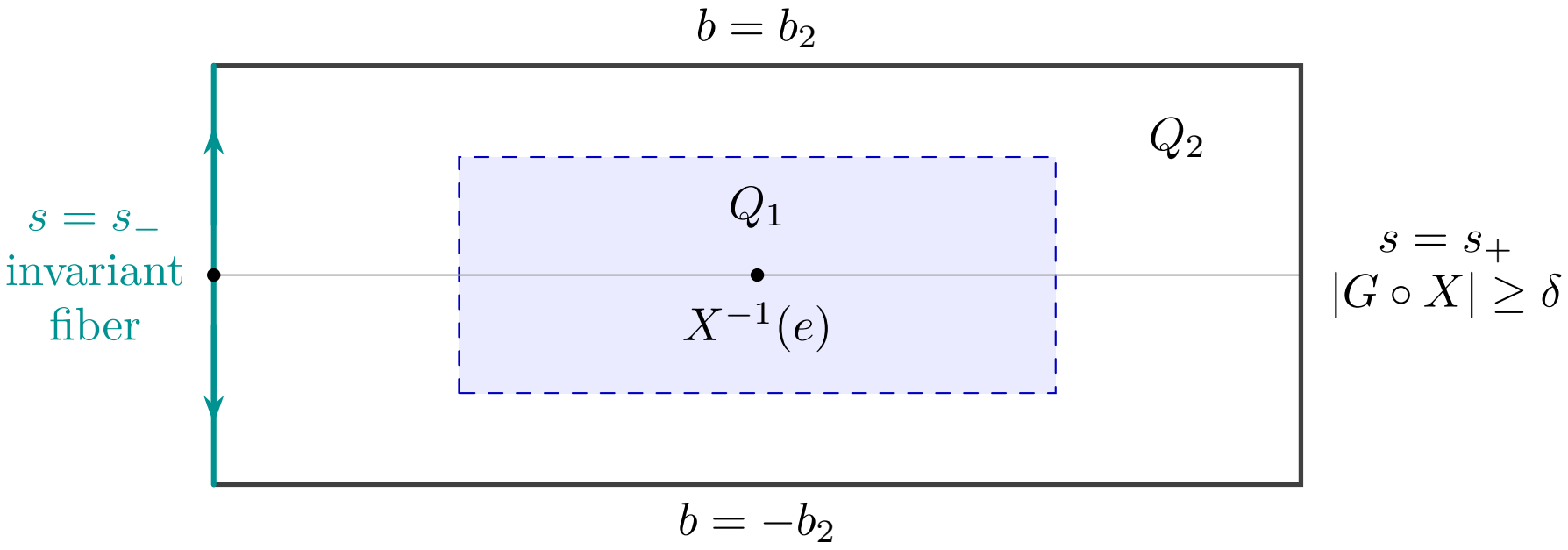

Now suppose for contradiction that~$s\notin S$, and write~$(b(t),s(t)):=X^{-1}(\Phi_t^G(x))\in Q_2$ for~$t\le0$. By Lemma~\ref{lem:cap}(ii), $\Phi_t^G(x)$ converges as~$t\to-\infty$ to a stationary point~$q(s_x)\in X(Q_2)$ ($s_x\in I_*$) crossed by a stationary arc. Since all stationary points in the chart lie on~$b=0$, this arc covers an open interval~$(s_x-\varepsilon,s_x+\varepsilon)\subset S$. Because~$s(0)=s\notin S$, we have~$|s(0)-s_x|\ge\varepsilon$, while~$s(t)\to s_x$ as~$t\to-\infty$. By the intermediate value theorem, there exists~$t_1<0$ with
\begin{equation*}
 |s(t_1)-s_x|=\frac{\varepsilon}{2}\,,
\end{equation*}
so~$s(t_1)\in S$ and~$s(t_1)\ne s_x$. By~\eqref{eq:backward-fiber-limit}, $\Phi_t^G(x)\to q(s(t_1))\ne q(s_x)$ as~$t\to-\infty$, a contradiction. Thus~\eqref{eq:confinement-implication} holds.

\textbf{Step 3. Proof of~\eqref{eq:fiber-source}.} Since~$S\cap I_*$ is relatively closed in~$I_*$, the set~$I\setminus S$ is open in~$I$. On each connected component~$(-b_1,b_1)\times I'$ of~$(-b_1,b_1)\times(I\setminus S)$, the image of~$\Theta\circ X$ is a connected subset of~$[0,\infty)$ containing no positive regular value by~\eqref{eq:confinement-implication}. Because positive regular values are dense in~$(0,\infty)$ by Lemma~\ref{lem:cap}(i), this image must be a single point; that is, $\Theta\circ X$ is constant on~$(-b_1,b_1)\times I'$. Using~\eqref{eq:Y-initial}, it follows that~$\Theta(X(b,s))=\Theta(q(s))$ and~$F'(s)=0$ for all~$s\in I\setminus S$.

For~$s\in S\cap I$, conservation of~$\Theta$ in~\eqref{eq:area} and~\eqref{eq:backward-fiber-limit} give~$\Theta(X(b,s))=\Theta(q(s))$.
\end{proof}

\subsection{Analytic fibers and continuation}\label{sec:continuation}

By Lemma~\ref{lem:confinement}, every open subinterval of~$I\setminus S$ corresponds to a vacuum strip on which~$\Theta$ is constant and hence~$\Omega=0$ by Lemma~\ref{lem:vac}. To rule out such strips and prove Proposition~\ref{prop:local-min}, we first establish real analyticity of the transverse fibers~$b\mapsto X(b,s)$ by combining the differentiated dilation equation~\eqref{eq:diff-dilation} with~\eqref{eq:fiber-source} in Appendix~\ref{app:transverse-analyticity}. We then show that nonisolated stationary points cannot terminate at an analytic invariant fiber bordering a vacuum region.

\begin{lemma}[Transverse analyticity]\label{lem:analytic}
In the chart of Lemma~\ref{lem:fibers}, on the open rectangle~$Q_1=(-b_1,b_1)\times I$ from Lemma~\ref{lem:confinement} (where~\eqref{eq:fiber-source} holds), $b\mapsto X(b,s)$ is real analytic near~$b=0$ for every~$s\in I$.
\end{lemma}

\begin{proof}
See Appendix~\ref{app:transverse-analyticity}.
\end{proof}

A stationary arc cannot end on an analytic transverse invariant curve if~$\Omega=0$ on the other side. The continuation requires only a sequence of stationary points accumulating at the crossing.

\begin{lemma}[Continuation into vacuum]\label{clm:vacuum-continuation}
Let $q_*$ be a nonisolated stationary point off the axis, with smooth fields satisfying~\eqref{eq:area} near $q_*$. Suppose a regular embedded analytic curve $\gamma$ through $q_*$ is tangent to $G$ and $\gamma'(0)$ spans the $3/2$ eigendirection. If $\Omega=0$ on one full local side of $\gamma$, a stationary half-arc enters that side transversely to $\gamma$.
\end{lemma}

Figure~\ref{fig:vacuum-continuation} illustrates Lemma~\ref{clm:vacuum-continuation}. Along the analytic invariant curve~$\gamma$, the forward drift (teal arrows) points away from~$q_*$ in the $3/2$ eigendirection, while stationary points (dots) accumulate at~$q_*$ along~$\ker(\nabla G)(q_*)$, forcing a stationary half-arc (red) transversely into the vacuum side~$U^+$.

\begin{figure}[!htbp]
 \centering
 \begin{tikzpicture}[
   font=\small, line cap=round,
   boundary/.style={draw=fiberteal,line width=1.05pt},
   flow arrow/.style={-{Stealth[length=2mm,width=1.4mm]}},
   coordinate axis/.style={-{Stealth[length=1.2mm,width=.9mm]},draw=black!75,line width=.45pt},
   forced/.style={draw=red!65!black,line width=1.1pt,dash pattern=on 3pt off 2pt},
   declare function={zeroHeight(\x)=.135*\x+.009*\x*\x;}
 ]
  \fill[blue!8] (0,-1.15) rectangle (4.48,1.20);
  \draw[black!28,line width=.45pt] (-4.48,-1.15) rectangle (4.48,1.20);
  \draw[boundary] (0,-1.15)--(0,1.20);
  \draw[boundary,flow arrow] (0,.35)--(0,.86);
  \draw[boundary,flow arrow] (0,-.28)--(0,-.81);
  \foreach \x in {-3.78,-2.98,-2.30,-1.72,-1.23,-.83,-.51,-.26}
    \fill (\x,{zeroHeight(\x)}) circle[radius=1.35pt];
  \draw[forced] plot[domain=0:3.79,variable=\x] (\x,{zeroHeight(\x)});
  \fill (0,0) circle[radius=1.7pt];
  \draw[coordinate axis] (-4.18,-.98)--(-3.60,-.98) node[right,inner sep=1pt] {$u$};
  \draw[coordinate axis] (-4.18,-.98)--(-4.18,-.52) node[above,inner sep=1pt] {$v$};
  \node[left,text=fiberteal] at (0,.89) {$\gamma=\{u=0\}$};
  \node[below left=2pt] at (0,-.05) {$q_*$};
  \node at (-2.39,.26) {stationary points};
  \node at (2.29,.94) {$U^+=\{u>0\}\;(\Omega=0)$};
  \node[text=red!65!black] at (2.29,-.38) {forced stationary half-arc};
 \end{tikzpicture}
 \caption{Continuation across the analytic curve~$\gamma$.}
 \label{fig:vacuum-continuation}
\end{figure}
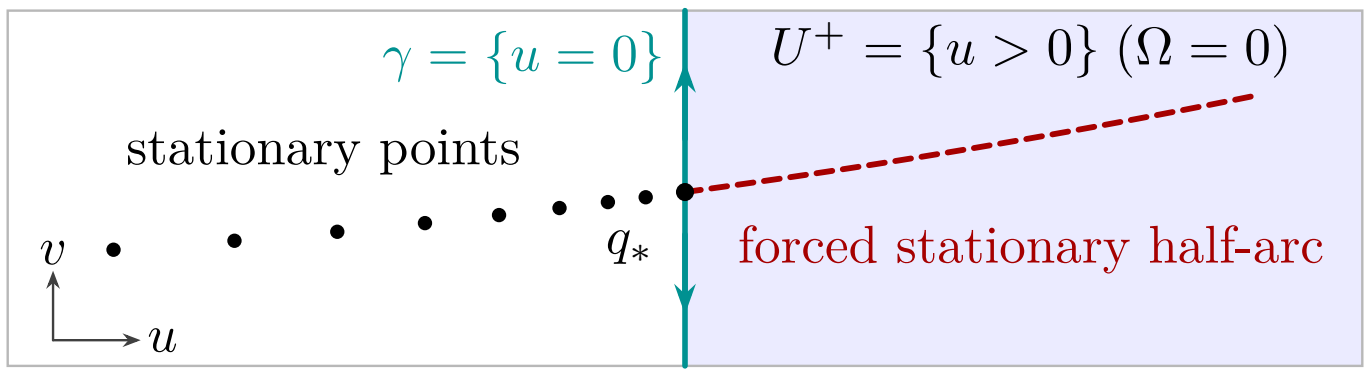

\begin{proof}[Proof of Lemma~\ref{clm:vacuum-continuation}]
Parametrize $\gamma(t)=(y(t),z(t))$ with $\gamma(0)=q_*$. Tangency and~\eqref{eq:area} give
\begin{equation}\label{eq:vacuum-boundary-data}
 0=G_1z'-G_2y'=yz'-\tfrac z2 y'-(\psi\circ\gamma)'\,.
\end{equation}
Since $\gamma$ is analytic, integrating~\eqref{eq:vacuum-boundary-data} gives analytic Dirichlet data $\psi\circ\gamma$ on the vacuum side~$U^+$. There~\eqref{eq:area} gives
\begin{equation*}
 2y\psi_{yy}+\psi_{zz}=0\,.
\end{equation*}
On a small ball about~$q_*$ we have~$y\ge c_0>0$. The operator is uniformly elliptic with analytic coefficients, the scalar Dirichlet condition is complementing, and~$\psi$ is smooth up to the boundary. Local analytic boundary regularity~\cite[Theorem~2.7.1(i)]{CDN} and~\eqref{eq:area} make $\psi$ and $G$ analytic up to~$\gamma$ from~$U^+$.

As in Figure~\ref{fig:vacuum-continuation}, let $\nu$ be the unit normal to~$\gamma$ at~$q_*$ pointing into~$U^+$. The analytic inverse function theorem makes $(u,v)\mapsto\gamma(v)+u\,\nu$ a local real-analytic chart near~$q_*$, with
\[
 \gamma=\{u=0\},\qquad
 U^+=\{u>0\},\qquad
 \partial_v|_{q_*}=\gamma'(0)\,.
\]
By~\eqref{eq:stationary-linearization} and $\diver G=3/2$, $\nabla G(q_*)$ has rank one and kernel transverse to~$\gamma'(0)$. Choose $G_j$ with $\nabla G_j(q_*)\ne0$, and view $G_1,G_2$ in~$(u,v)$; then
\[
 G_j(0,0)=0,\qquad
 \partial_v G_j(0,0)=\nabla G_j(q_*)\cdot\gamma'(0)\ne0
 \quad\Longrightarrow\quad
 \{G_j=0\}=\{(u,h(u))\}
\]
locally, with $h(0)=0$. Extending the convergent series of~$G_j$ from $u\ge0$ across $u=0$ makes $h$ analytic on $u\ge0$ near~$0$ by uniqueness.

Hence $g(u):=G_{3-j}(u,h(u))$ is smooth near~$0$ and analytic on $u\ge0$. Since $h(0)=0$, the accumulating stationary points give distinct zeros $u_n\ne0$ of~$g$ tending to~$0$, forcing
\[
 g^{(m)}(0)=0\quad(m\ge0)
 \qquad\Longrightarrow\qquad
 g\equiv0\quad\text{for }u\ge0\text{ near }0\,.
\]
Indeed, a first nonzero $g^{(m)}(0)$ would give $g(u)=u^m(g^{(m)}(0)/m!+o(1))$, contradicting $g(u_n)=0$. Thus $\{(u,h(u)):u\ge0\}$ is a stationary half-arc entering~$U^+$ transversely to $\gamma=\{u=0\}$.
\end{proof}

\begin{proof}[Proof of Proposition~\ref{prop:local-min}]
Let~$Q_1=(-b_1,b_1)\times I$, with~$0\in I\subset I_*$, be the open rectangle from Lemma~\ref{lem:confinement}. Since~$K$ is relatively closed in~$D$ and~$q(0)=e\in K$, the set~$S\cap I$ is relatively closed in~$I$ and contains~$0$.

Suppose~$I\setminus S\ne\varnothing$. Because~$S\cap I$ is relatively closed in~$I$ and contains~$0$, there is a connected component~$I'$ of~$I\setminus S$ with an endpoint~$s_*\in S\cap I$. By Lemma~\ref{lem:confinement} and~\eqref{eq:fiber-source}, $\Theta(X(b,s))=F(s)$ with~$F'=0$ on~$I'$. Hence~$\Theta$ is constant on the open strip
\begin{equation*}
 V=X\bigl((-b_1,b_1)\times I'\bigr)\,.
\end{equation*}
By Lemma~\ref{lem:vac}, $\Omega=0$ on~$V$, so~$V$ is a vacuum region.

By Lemma~\ref{lem:analytic}, the fiber
\begin{equation*}
 \gamma(b)=X(b,s_*)
\end{equation*}
is real analytic near~$b=0$. Since~$s_*\in S$, the point~$q(s_*)$ is a nonisolated stationary point, and~\eqref{eq:stationary-fiber} gives
\begin{equation*}
 G\bigl(\gamma(b)\bigr)=\kappa b\gamma'(b)\,,
\end{equation*}
with~$\gamma'(0)=v(s_*)$ spanning the~$\kappa$-eigenspace of~$DG(q(s_*))$ by~\eqref{eq:stationary-linearization} and Lemma~\ref{lem:fibers}. Moreover, because~$X$ is a diffeomorphism on~$Q_1$ and~$s_*\in I$ is an endpoint of~$I'$, the strip~$V$ fills one local side of~$\gamma$ near~$q(s_*)$.

Applying Lemma~\ref{clm:vacuum-continuation}, we obtain a stationary half-arc entering~$V$. Every interior point of this half-arc is a nonisolated stationary point and therefore lies in~$K$. Since all stationary points in the chart lie on~$b=0$, there exists~$s\in I'$ such that~$q(s)\in K$. This contradicts~$I'\subset I\setminus S$.

Therefore~$I\subset S$, and in the open neighborhood~$W=X(Q_1)\subset A$ of~$e$, the stationary set is exactly
\begin{equation*}
 \{G=0\}\cap W=\{q(s):s\in I\}\,.
\end{equation*}
Since~$q$ is a smooth embedded curve, the conclusion follows.
\end{proof}

\medskip
\noindent\textbf{Formal verification.}
The complete proof presented in this paper has been formally verified in Lean~4.29.0 with Mathlib, including Theorem~\ref{thm:main}, Corollaries~\ref{cor:no-swirl-stagnation}--\ref{cor:sublinear}, Proposition~\ref{lem:disk}, the global Lyapunov and backward speed reduction in Section~\ref{sec:bounded-domain}, the dilation chart, confinement, and vacuum-continuation arguments in Section~\ref{sec:local-min} and Appendix~\ref{app:dilation}, and the transverse analyticity estimates in Appendix~\ref{app:transverse-analyticity}.
All formalized results compile without \texttt{sorry} placeholders or custom axioms, relying only on the standard Lean axioms \texttt{propext}, \texttt{Classical.choice}, and \texttt{Quot.sound}.
The Lean formalization and verification scripts are available at \url{https://github.com/ChangheYang1999/EulerNonexistenceLean}.

\appendix
\numberwithin{equation}{section}
\section{Proof of the dilation lemma}\label{app:dilation}

\begin{proof}[Proof of Lemma~\ref{lem:dilation-general}]
\textbf{Step 1. Reformulation as an integral equation.} Since the value and first derivative of~$W$ at~$t=0$ are prescribed, we write
\begin{equation*}
 W(t)=a+tu+w(t)
\end{equation*}
and solve for the remainder~$w$ in the Banach space
\begin{equation*}
 E=\bigl\{w\in C^2([-1,1],\R^2):w(0)=w'(0)=0\bigr\}\,,
\end{equation*}
equipped with the norm
\begin{equation*}
 \|w\|_E=\|w''\|_\infty\,.
\end{equation*}
Substituting this decomposition into the modified dilation equation~\eqref{eq:modified-dilation} gives
\begin{equation*}
 \kappa tw'(t)=G\bigl(a+tu+w(t)\bigr)-G(a)-tDG(a)u\,.
\end{equation*}
To invert the dilation operator on functions vanishing to second order at the origin, define
\begin{equation*}
 (\mathcal T h)(t)=\int_0^1\frac{h(rt)-h(0)-rth'(0)}{r}\,\dd r\,.
\end{equation*}
The subtraction of the constant and linear terms ensures that~$\mathcal T h\in E$. Direct differentiation gives
\begin{equation*}
 t(\mathcal T h)'(t)=h(t)-h(0)-th'(0)\,.
\end{equation*}
Consequently, the equation for~$w$ is equivalent to the integral equation
\begin{equation}\label{eq:dilation-ift}
 \kappa w=\mathcal T\bigl[t\mapsto G(a+tu+w(t))\bigr]\,.
\end{equation}
Furthermore,
\begin{equation*}
 (\mathcal T h)''(t)=\int_0^1 rh''(rt)\,\dd r\,,
\end{equation*}
so
\begin{equation}\label{eq:T-norm-bound}
 \|\mathcal T h\|_E\le\frac12\|h''\|_\infty\,.
\end{equation}
This factor~$1/2$ will ensure the invertibility of the linearized equation.

\textbf{Step 2. Application of the implicit function theorem.} Define
\begin{equation*}
 \mathcal F(a,u,w)=\kappa w-\mathcal T\bigl[t\mapsto G(a+tu+w(t))\bigr]\,.
\end{equation*}
Since~$G$ is smooth and~$\mathcal T$ is a bounded linear operator from~$C^2$ to~$E$, the map~$\mathcal F$ is smooth near~$(e,0,0)$. At this point,
\begin{equation*}
 \mathcal F(e,0,0)=0\,,
\end{equation*}
and its derivative with respect to~$w$ is
\begin{equation*}
 D_w\mathcal F(e,0,0)h=\kappa h-\mathcal T\bigl[DG(e)h\bigr]\,.
\end{equation*}
Choose the Euclidean norm associated with an eigenbasis of~$DG(e)$, in which
\begin{equation*}
 DG(e)=\begin{pmatrix}\kappa&0\\0&0\end{pmatrix}\,.
\end{equation*}
Using the estimate~\eqref{eq:T-norm-bound} for~$\mathcal T$, we obtain
\begin{equation*}
 \bigl\|\mathcal T\bigl[DG(e)h\bigr]\bigr\|_E\le\frac{\kappa}{2}\|h\|_E\,.
\end{equation*}
Hence
\begin{equation*}
 D_w\mathcal F(e,0,0)=\kappa\left(I-\frac1\kappa\mathcal T DG(e)\right)
\end{equation*}
is invertible by the Neumann series. The Banach implicit function theorem therefore gives a unique small solution~$w_{a,u}\in E$ depending smoothly on~$(a,u)$.

\textbf{Step 3. Dilation symmetry.} For~$|\lambda|\le1$, define the dilation operator
\begin{equation*}
 (D_\lambda h)(t)=h(\lambda t)\,.
\end{equation*}
By the definition of~$\mathcal T$,
\begin{equation*}
 \mathcal T D_\lambda=D_\lambda\mathcal T\,.
\end{equation*}
Moreover, $D_\lambda$ maps~$E$ into itself and satisfies
\begin{equation*}
 \|D_\lambda w\|_E\le\lambda^2\|w\|_E\,.
\end{equation*}
Applying~$D_\lambda$ to the integral equation~\eqref{eq:dilation-ift} for~$w_{a,u}$, we find that
\begin{equation*}
 \kappa D_\lambda w_{a,u}
 =\mathcal T\bigl[t\mapsto G\bigl(a+t\lambda u+D_\lambda w_{a,u}(t)\bigr)\bigr]\,.
\end{equation*}
Thus~$D_\lambda w_{a,u}$ solves the same equation as~$w_{a,\lambda u}$. By local uniqueness, after choosing the parameter and solution neighborhoods to be invariant under these dilations,
\begin{equation*}
 w_{a,\lambda u}(t)=w_{a,u}(\lambda t)\,.
\end{equation*}
This completes the proof.
\end{proof}
\section{Transverse analyticity}
\label{app:transverse-analyticity}

In this appendix we prove Lemma~\ref{lem:analytic}.
We first derive an elliptic system for $P=G\circ X$ in the
chart coordinates. We then combine the elliptic estimates for
$P$ with the $1/n$ gain provided by the differentiated dilation
equation to establish factorial bounds for the transverse
derivatives of $X$.

\subsection{Elliptic system in chart coordinates}
\label{app:vorticity-source}

Recall from Lemmas~\ref{lem:fibers} and~\ref{lem:confinement} that $X=(y,z)$, $J=\det DX$, and
\[
 \Theta(X(b,s))=F(s):=\Theta(q(s))
\]
on $Q_1$, with $F'(s)=0$ for $s\in I\setminus S$ by
\eqref{eq:fiber-source}.
Write $P=G\circ X=(P^y,P^z)=(G_1\circ X,G_2\circ X)$.
Since $J=y_bz_s-y_sz_b$, the inverse Jacobian matrix is
\[
 (DX)^{-1}=\frac1J\begin{pmatrix}z_s&-y_s\\-z_b&y_b\end{pmatrix},
\]
so under $X$ the derivatives $\partial_y,\partial_z$ pull back to $J^{-1}L_y,J^{-1}L_z$, where
\[
 L_y=z_s\partial_b-z_b\partial_s,
 \qquad
 L_z=-y_s\partial_b+y_b\partial_s.
\]
In particular, pulling back $\diver G=\partial_y G_1+\partial_z G_2=\kappa$ from \eqref{eq:area} and multiplying by $J$ gives
\begin{equation}\label{eq:div-pullback}
 L_yP^y+L_zP^z=\kappa J.
\end{equation}
We first express the vorticity source in terms of $X$.

Write $\omega_X=\Omega\circ X$.
If $F'(s)=0$, then
\[
 \nabla\Theta(X(b,s))=0.
\]
By Lemma~\ref{lem:vac}, we have
\begin{equation}\label{eq:omega-zero-case}
 \omega_X(b,s)=0.
\end{equation}

If $F'(s)\ne0$, a whole interval around $s$ belongs to $S$
by \eqref{eq:fiber-source} and continuity of $F'$.
Hence, by \eqref{eq:stationary-fiber}, $P=(\kappa by_b,\kappa bz_b)$ on a strip around $s$.
Substituting this into \eqref{eq:div-pullback} gives
\[
 \begin{aligned}
 \kappa J
 &=z_s\partial_b(\kappa by_b)-z_b\partial_s(\kappa by_b)
   -y_s\partial_b(\kappa bz_b)+y_b\partial_s(\kappa bz_b)\\
 &=\kappa(y_bz_s-y_sz_b)
   +\kappa b(y_{bb}z_s+y_bz_{bs}-y_{bs}z_b-y_sz_{bb})\\
 &=\kappa J+\kappa b\,\partial_b(y_bz_s-y_sz_b)
  =\kappa J+\kappa bJ_b,
 \end{aligned}
\]
and therefore $bJ_b=0$.
Together with $J(0,s)=1$ from \eqref{eq:J-initial} and continuity, this implies
\begin{equation}\label{eq:J-equals-one}
 J(b,s)=1.
\end{equation}

Applying $\partial_z\mapsto J^{-1}L_z$ to $\Theta\circ X=F(s)$ and using \eqref{eq:J-equals-one}, we obtain
\begin{equation}\label{eq:theta-z-pullback}
 \Theta_z\circ X=J^{-1}L_zF(s)=\frac{F'(s)y_b}{J}=F'(s)y_b.
\end{equation}
By \eqref{eq:stationary-fiber}, $(G\cdot\nabla\Omega)\circ X=\kappa b\,\partial_b\omega_X$.
With $\kappa=3/2$ and \eqref{eq:theta-z-pullback}, the vorticity
equation $G\cdot\nabla\Omega+\frac32\Omega=\Theta_z/(4y^2)$ in
\eqref{eq:area} therefore becomes
\[
 \kappa\partial_b(b\omega_X)
 =\kappa(b\partial_b\omega_X+\omega_X)
 =\frac{F'(s)y_b}{4y^2}.
\]
Integrating from $0$ to $b$, we obtain
\[
 \kappa b\omega_X
 =\frac{F'(s)}4
 \left(\frac1{y(0,s)}-\frac1{y(b,s)}\right).
\]
Since $\kappa=3/2$, for $b\ne0$ this gives
\begin{equation}\label{eq:vorticity-diff-quot}
 2y\omega_X
 =\frac{F'(s)}{3y(0,s)}
 \frac{y(b,s)-y(0,s)}b.
\end{equation}

Define the dilation operator
\[
 (D_\theta f)(b,s):=f(\theta b,s),
 \qquad 0\le\theta\le1.
\]
By the fundamental theorem of calculus,
\begin{equation}\label{eq:y-ftc}
 \frac{y(b,s)-y(0,s)}b
 =\int_0^1 D_\theta\partial_b y\,\dd\theta.
\end{equation}

Recall that $J=1$ when $F'(s)\ne0$, whereas $\omega_X=0$
when $F'(s)=0$. Combining the two cases, we obtain
\begin{equation}\label{eq:source}
 2yJ\omega_X
 =c(s)\int_0^1 D_\theta\partial_b y\,\dd\theta,
\end{equation}
where
\begin{equation}\label{eq:c-def}
 c(s)=\frac{F'(s)}{3y(0,s)}.
\end{equation}
The identity holds throughout $Q_1$, including $b=0$ by
continuity. In particular, the coefficient $c(s)$ is smooth
and independent of $b$.

We now assemble the elliptic system for $P=(P^y,P^z)$.
Evaluating the weighted curl equation
$\partial_z G_1-2y\partial_y G_2=2y\Omega$ from \eqref{eq:area}
at $X$ via $\partial_y\mapsto J^{-1}L_y$ and $\partial_z\mapsto J^{-1}L_z$,
and multiplying by $J$, gives
\[
 J^{-1}L_zP^y-2yJ^{-1}L_yP^z=2y\omega_X
 \qquad\Longrightarrow\qquad
 L_zP^y-2yL_yP^z=2yJ\omega_X.
\]
Combining this with \eqref{eq:div-pullback} and \eqref{eq:source}, we obtain
\begin{equation}\label{eq:E}
 \mathcal EP:=
 \begin{pmatrix}
  L_yP^y+L_zP^z\\
  L_zP^y-2yL_yP^z
 \end{pmatrix}
 =
 \begin{pmatrix}
  \kappa J\\
  c(s)\displaystyle\int_0^1
  D_\theta\partial_b y\,\dd\theta
 \end{pmatrix}.
\end{equation}

The symbol of the system in physical coordinates,
omitting the factor $i$, is
\[
 \begin{pmatrix}
  \xi_y&\xi_z\\
  \xi_z&-2y\xi_y
 \end{pmatrix},
\]
whose determinant is $-2y\xi_y^2-\xi_z^2$.
Since $y>0$ and $J>0$, the operator $\mathcal E$
is uniformly elliptic on every compact subrectangle of $Q_1$.

The important structural property of \eqref{eq:E} is that
its coefficients depend polynomially on $y$ and $DX$,
while its right-hand side involves only first derivatives
of $X$ and a smooth coefficient depending on $s$ alone.

\subsection{Transverse analyticity estimates}
\label{app:analytic-estimates}

\begin{proof}[Completion of the proof of Lemma~\ref{lem:analytic}]
Fix $s_*\in I$ and choose a rectangle $Q$ centered at
$(0,s_*)$ with $\overline Q\subset Q_1$.

\textbf{Step 1. Preliminary estimates.}
Let $Q_\rho$ be the rectangle obtained by moving each edge
of $Q$ inward by a distance $\rho$.
Choose $\rho_0\le1$ sufficiently small so that the side
lengths of $Q_\rho$ are uniformly bounded below.
Thus $Q_\rho$ shrinks as $\rho$ increases, and
\[
 Q_\rho\Subset Q_{\rho'}
 \qquad\text{whenever }0<\rho'<\rho\le\rho_0.
\]

\emph{Interior elliptic estimate.}
Since $\mathcal E$ is a first-order
uniformly elliptic operator on $\overline Q$, the standard
localized elliptic estimate (from Friedrichs' inequality~\cite[Section~3.6]{Narasimhan85}) gives
\begin{equation}\label{eq:elliptic-interior}
 \|f\|_{H^3(Q_\rho)}
 \le C\left(
 \|\mathcal Ef\|_{H^2(Q_{\rho'})}
 +\frac1{\rho-\rho'}
 \|f\|_{H^2(Q_{\rho'})}
 \right)
\end{equation}
for $0<\rho'<\rho\le\rho_0$.
\revision{To see the dependence on $\rho-\rho'$, apply the first-order
elliptic estimate to $\chi\partial^\alpha f$ for $|\alpha|\le2$, where
$\chi\in C_c^\infty(Q_{\rho'})$ equals one on $Q_\rho$ and
$\|\nabla\chi\|_{L^\infty}\le C/(\rho-\rho')$. Only first derivatives of
$\chi$ occur, and $[\mathcal E,\partial^\alpha]$ has order at most two
with bounded coefficients on $\overline Q$.}

For $n\ge2$, taking $\rho'=(1-1/n)\rho$ and applying
\eqref{eq:elliptic-interior} to $\partial_b^n P$, we obtain
\begin{equation}\label{eq:elliptic}
 \|\partial_b^n P\|_{H^3(Q_\rho)}
 \le C\left(
 \|\mathcal E\partial_b^n P\|_{H^2(Q_{\rho'})}
 +\frac n\rho
 \|\partial_b^n P\|_{H^2(Q_{\rho'})}
 \right).
\end{equation}
All constants below are independent of $n$ and $\rho$.

\emph{Dilation estimates.}
Recall that the dilation operator $D_\theta$ satisfies
\[
 \partial_bD_\theta=\theta D_\theta\partial_b,
 \qquad
 \partial_sD_\theta=D_\theta\partial_s.
\]
Since the dilation maps $Q_\rho$ into itself, a change
of variables together with these differentiation identities gives
\begin{equation}\label{eq:dilation-sobolev}
 \|D_\theta f\|_{H^m(Q_\rho)}
 \le\theta^{-1/2}\|f\|_{H^m(Q_\rho)},
\end{equation}
for $0<\theta\le1$ and every nonnegative integer $m$.

By the differentiated dilation equation
\eqref{eq:diff-dilation}, for $n\ge2$,
\[
 \kappa(b\partial_b+n)\partial_b^n X
 =\partial_b^n P.
\]
Consequently,
\[
 \frac{\dd}{\dd\theta}
 \left(\theta^nD_\theta\partial_b^n X\right)
 =\frac{\theta^{n-1}}{\kappa}
 D_\theta\partial_b^n P.
\]
Since $X$ is smooth, the expression inside the derivative
vanishes at $\theta=0$.
Integrating from $0$ to $1$ gives
\[
 \partial_b^n X
 =\frac1\kappa\int_0^1
 \theta^{n-1}D_\theta\partial_b^n P\,\dd\theta.
\]
Applying \eqref{eq:dilation-sobolev} with $m=3$, we obtain
\[
 \begin{aligned}
 \|\partial_b^n X\|_{H^3(Q_\rho)}
 &\le\frac1\kappa
 \int_0^1\theta^{n-3/2}\,\dd\theta\,
 \|\partial_b^n P\|_{H^3(Q_\rho)}\\
 &=\frac{\|\partial_b^n P\|_{H^3(Q_\rho)}}
 {\kappa(n-\frac12)}.
 \end{aligned}
\]

For $Z=X,P$, define the normalized derivative bounds
\begin{equation}\label{eq:analytic-norm}
 [Z]_n:=
 \sup_{0<\rho\le\rho_0}
 \frac{\rho^n}{n!}
 \|\partial_b^n Z\|_{H^3(Q_\rho)}.
\end{equation}
The preceding estimate yields
\begin{equation}\label{eq:gain}
 [X]_n\le
 \frac{[P]_n}{\kappa(n-\frac12)},
 \qquad n\ge2.
\end{equation}

\medskip
\textbf{Step 2. Recurrence for the normalized derivative bounds.}
Set
\[
 M_n=[P]_n+[X]_n.
\]
We aim to establish the recurrence
\begin{equation}\label{eq:recursion}
 \begin{aligned}
 M_n\le C\bigg(
 &M_{n-1}+\frac{M_n}{n}\\
 &+\sum_{\substack{i+j=n\\i,j\ge1}}M_iM_j\\
 &+\sum_{\substack{i+j+k=n\\i,j,k\ge1}}M_iM_jM_k
 \bigg),\qquad n\ge2.
 \end{aligned}
\end{equation}

To estimate $\mathcal E\partial_b^nP$ in the interior
elliptic estimate \eqref{eq:elliptic}, we write
\[
 \mathcal E\partial_b^nP
 =\partial_b^n(\mathcal EP)
 -[\partial_b^n,\mathcal E]P.
\]
Using the elliptic system \eqref{eq:E}, we have
\[
 \partial_b^n(\mathcal EP)
 =
 \begin{pmatrix}
  \kappa\partial_b^nJ\\
  c(s)\displaystyle\int_0^1
  \theta^nD_\theta\partial_b^{n+1}y\,\dd\theta
 \end{pmatrix},
\]
where we have used
\[
 \partial_b^nD_\theta
 =\theta^nD_\theta\partial_b^n.
\]
The interior elliptic estimate therefore gives
\begin{equation}\label{eq:elliptic-expanded}
 \begin{aligned}
 &\|\partial_b^nP\|_{H^3(Q_\rho)}\\
 &\quad\le C\bigg(
 \frac n\rho\|\partial_b^nP\|_{H^2(Q_{\rho'})}\\
 &\qquad+\left\|
 c(s)\int_0^1\theta^nD_\theta
 \partial_b^{n+1}y\,\dd\theta
 \right\|_{H^2(Q_{\rho'})}\\
 &\qquad+\|\partial_b^nJ\|_{H^2(Q_{\rho'})}\\
 &\qquad+\|[\partial_b^n,\mathcal E]P\|_{H^2(Q_{\rho'})}
 \bigg).
 \end{aligned}
\end{equation}
We estimate these terms after multiplication by $\rho^n/n!$,
using throughout
\[
 \left(\frac{\rho}{\rho'}\right)^n
 =\left(\frac{n}{n-1}\right)^n\le4.
\]

\emph{Cutoff term.}
Since
\[
 \|\partial_b^nP\|_{H^2(Q_{\rho'})}
 \le
 \|\partial_b^{n-1}P\|_{H^3(Q_{\rho'})},
\]
we obtain
\[
 \begin{aligned}
 &\frac{\rho^n}{n!}\frac n\rho
 \|\partial_b^nP\|_{H^2(Q_{\rho'})}\\
 &\quad\le
 \frac{\rho^{n-1}}{(n-1)!}
 \|\partial_b^{n-1}P\|_{H^3(Q_{\rho'})}\\
 &\quad\le4[P]_{n-1}.
 \end{aligned}
\]

\emph{Vorticity source.}
Applying the Sobolev dilation estimate
\eqref{eq:dilation-sobolev} with $m=2$, we have
\[
 \begin{aligned}
 &\left\|
 c(s)\int_0^1\theta^nD_\theta
 \partial_b^{n+1}y\,\dd\theta
 \right\|_{H^2(Q_{\rho'})}\\
 &\quad\le
 C\int_0^1\theta^{n-\frac12}\,\dd\theta\,
 \|\partial_b^{n+1}y\|_{H^2(Q_{\rho'})}\\
 &\quad\le
 \frac{C}{n+\frac12}
 \|\partial_b^nX\|_{H^3(Q_{\rho'})}.
 \end{aligned}
\]
Hence its normalized contribution is bounded by
\[
 \frac{C}{n+\frac12}[X]_n.
\]

\emph{Jacobian and commutator terms.}
Since
\[
 J=y_bz_s-y_sz_b,
\]
the Leibniz rule gives
\[
 \begin{aligned}
 \partial_b^nJ
 =\sum_{i+j=n}\frac{n!}{i!j!}
 \bigl(
 &(\partial_b^iy_b)(\partial_b^jz_s)\\
 &-(\partial_b^iy_s)(\partial_b^jz_b)
 \bigr).
 \end{aligned}
\]

The commutator has a similar product structure.
From the explicit expression for $\mathcal E$ in
\eqref{eq:E}, its terms arise from products of components
of $DX$ and $DP$, possibly with an additional factor $y$.

For example, up to a constant factor, the term
$yz_s\partial_bP^z$ contributes
\[
 \begin{aligned}
 &\partial_b^n(yz_s\partial_bP^z)
 -yz_s\partial_b^{n+1}P^z\\
 &\quad=
 \sum_{\substack{i+j+k=n\\i+j\ge1}}
 \frac{n!}{i!j!k!}
 (\partial_b^iy)
 (\partial_b^jz_s)
 (\partial_b^k\partial_bP^z).
 \end{aligned}
\]
In particular, the term in which all $n$ derivatives
fall on $DP$ cancels in the commutator.

Thus, every product in the differentiated Jacobian
and the commutator involves at most three factors
from $y,DX,DP$, with at least one $b$-derivative
falling on $y$ or $DX$.

Using the uniform Sobolev algebra estimate
\[
 \|fg\|_{H^2(Q_{\rho'})}
 \le C\|f\|_{H^2(Q_{\rho'})}
 \|g\|_{H^2(Q_{\rho'})},
\]
we distinguish two cases.

If all $n$ derivatives fall on a single factor,
that factor must be $y$ or a component of $DX$.
Since the undifferentiated factors have fixed bounds,
these terms are bounded in $H^2(Q_{\rho'})$ by
\[
 C\|\partial_b^nX\|_{H^3(Q_{\rho'})}.
\]
After normalization, their contribution is bounded
by $C[X]_n$. The dilation gain \eqref{eq:gain} gives
\[
 C[X]_n\le\frac Cn M_n.
\]

Otherwise, the derivatives are distributed over
two or three factors.
Let $j_1,\ldots,j_k$ be their positive derivative
orders, where $k=2,3$ and
\[
 j_1+\cdots+j_k=n.
\]
The factorial normalization cancels the multinomial
coefficient:
\[
 \begin{aligned}
 \frac{\rho^n}{n!}\frac{n!}{j_1!\cdots j_k!}
 &=
 \left(\frac{\rho}{\rho'}\right)^n
 \prod_{\ell=1}^k
 \frac{(\rho')^{j_\ell}}{j_\ell!}\\
 &\le4\prod_{\ell=1}^k
 \frac{(\rho')^{j_\ell}}{j_\ell!}.
 \end{aligned}
\]
Each differentiated factor, together with its weight,
is therefore controlled in $H^2$ by $M_{j_\ell}$.
The undifferentiated factors have fixed bounds.

Summing over all products, we obtain
\[
 \begin{aligned}
 &\frac{\rho^n}{n!}\big(
 \|\partial_b^nJ\|_{H^2(Q_{\rho'})}\\
 &\qquad\qquad+
 \|[\partial_b^n,\mathcal E]P\|_{H^2(Q_{\rho'})}
 \big)\\
 &\quad\le C\bigg(
 \frac{M_n}{n}
 +\sum_{\substack{i+j=n\\i,j\ge1}}M_iM_j\\
 &\qquad\qquad+
 \sum_{\substack{i+j+k=n\\i,j,k\ge1}}M_iM_jM_k
 \bigg).
 \end{aligned}
\]

Substituting these estimates into
\eqref{eq:elliptic-expanded}
and taking the supremum over $\rho$, we obtain
\[
 \begin{aligned}
 \relax[P]_n\le C\bigg(
 &M_{n-1}+\frac{M_n}{n}\\
 &+\sum_{\substack{i+j=n\\i,j\ge1}}M_iM_j\\
 &+\sum_{\substack{i+j+k=n\\i,j,k\ge1}}M_iM_jM_k
 \bigg).
 \end{aligned}
\]
Finally, since the dilation gain \eqref{eq:gain} implies
\[
 M_n=[P]_n+[X]_n\le C[P]_n,
\]
we obtain the desired recurrence \eqref{eq:recursion}.

\medskip
\textbf{Step 3. Factorial bounds and analyticity.}
For all sufficiently large $n$, the term $CM_n/n$
in \eqref{eq:recursion} can be absorbed into the left-hand
side. Hence
\[
 M_n\le C\left(
 M_{n-1}
 +\sum_{\substack{i+j=n\\i,j\ge1}}M_iM_j
 +\sum_{\substack{i+j+k=n\\i,j,k\ge1}}M_iM_jM_k
 \right).
\]

Define the truncated generating function
\[
 S_N(r)=\sum_{n=1}^N M_nr^n.
\]
Multiplying the recurrence by $r^n$, summing over
sufficiently large $n\le N$, and bounding the finitely
many initial terms by $Cr$ yields
\[
 S_N(r)\le C\left(
 r+rS_N(r)+S_N(r)^2+S_N(r)^3
 \right),
\]
uniformly in $N$ for $0\le r\le1$.

Choose $\varepsilon>0$ sufficiently small and then
$r_*>0$ sufficiently small such that
\[
 C(r_*+r_*\varepsilon+\varepsilon^2+\varepsilon^3)
 <\varepsilon.
\]
Since $S_N(0)=0$, continuity implies
\[
 S_N(r)<\varepsilon,
 \qquad 0\le r\le r_*,
\]
for every $N$. In particular,
\[
 M_nr_*^n\le S_n(r_*)<\varepsilon,
\]
so that
\[
 [X]_n\le M_n\le\varepsilon r_*^{-n}.
\]

Returning to the definition \eqref{eq:analytic-norm}
and using Sobolev embedding, we obtain, on any fixed
interior inset $Q_\rho$,
\[
 \|\partial_b^n X\|_{L^\infty(Q_\rho)}
 \le C_\rho(\rho r_*)^{-n}n!.
\]
Taylor's theorem now gives real analyticity of
$b\mapsto X(b,s_*)$ near $b=0$.
\end{proof}

\vspace{0.2in}
\noindent
{\bf Acknowledgments}. The research was in part supported by the NSF Grant DMS 2508463, the Choi Family Gift Fund and Mike Yan Gift Fund.

\medskip
\noindent
\textbf{Use of AI.}
The initial mathematical ideas and proof were developed through
extensive interactions with ChatGPT Pro via the web interface,
using various models throughout the project. In the later stages,
GPT-6.3 Astra was used to substantially simplify and refine the
proof. Changhe Yang organized, refined, and verified the
mathematical arguments and assembled them into a coherent proof.
AI tools were also used extensively in the writing and revision
of the manuscript. The authors take full responsibility for the
mathematical results and the content of the manuscript.

\end{document}